%% file: NewSemifieldsDM_Nov27.tex
\documentclass[12pt]{amsart}
\input{settings}

\input{mymacros}

\theoremstyle{plain}
\newtheorem{thmintro}{Theorem}

\title{New semifields from Drinfeld modules}

\author{Giacomo Micheli}
\address{Department of Mathematics \& Statistics, The University of South Florida, Tampa, Florida, United States of America}
\email{gmicheli@usf.edu}

\author{Mihran Papikian}
\address{Department of Mathematics, Pennsylvania State University, University Park, Pennsylvania, United States of America}
\email{papikian@psu.edu}

\thanks{The first author was supported by NSF CAREER grant 2338424. The second author was supported in part by the Simons Foundation, award number MPS-TSM-00008093.}


\begin{document}

\begin{abstract}
Let $k=\F_{q^n}$ and let $\phi$ be the Drinfeld module over $k$ defined by $\phi_T=\tau^n$, whose endomorphism ring is the twisted
polynomial ring $\twist{k}$. For a prime $\fp$ of $\F_q[T]$ of degree $d$, a subspace of $\twist{k}$ of dimension $nd$ over $\F_q$ whose
nonzero elements act invertibly on the torsion module $\phi[\fp]$ defines a semifield of order $q^{nd}$. We study the invertibility
through the kernel of an endomorphism $u$, considered as a module over $\F_q[T]$: if $u$ has nonzero constant term and $\tau$-degree less than $2d$,
and does not act invertibly on $\phi[\fp]$, then its kernel is the direct sum of a line over $\F_{q^d}$ and a residual part, whose invariants are computed from the coefficients
of $u$ and from the action of $u$ on the torsion modules $\phi[T-\mu]$, $\mu\in \F_q^\times$. Using endomorphisms whose residual part
has dimension one over $\F_q$, we construct, for every prime power $q$ and every even $d\geq 4$, semifields of order $q^{2d}$ with center $\F_q$
whose left, middle and right nuclei have orders $q^2$, $q$ and $q^d$, and, for $q\geq 3$, semifields of order $q^8$ with center $\F_q$ whose
nuclei have orders $q^4$, $q$ and $q^2$. To the best of our knowledge, these nuclear parameters are not realized by the previously known
families of semifields.
\end{abstract}

\maketitle

%======================================================================
\section{Introduction}

\subsection{Semifields}\label{ssIntroSF}
Throughout, $q$ is a power of a prime and $\F_q$ is the field with $q$ elements.
A finite \textit{semifield} is a finite set $\cS$ with two operations, addition and multiplication $\circ$, such that $(\cS, +)$ is an abelian
group, both distributive laws hold, there is a multiplicative identity, and $a\circ b=0$ implies $a=0$ or $b=0$. The multiplication is
not assumed to be commutative or associative; an associative finite semifield is a finite field. Finite semifields are studied in
finite geometry, where they coordinatize a class of projective planes, and in coding theory, where the semifields of dimension $N$ over
$\F_q$ correspond to the $\F_q$-linear maximum rank distance codes in $\Mat_N(\F_q)$ with minimum distance $N$; see \cite{Knuth}, \cite{LP},
\cite{SheekeySurvey}.

The failure of associativity of $\cS$ is measured by its \textit{left, middle and right nuclei}
\begin{align*}
N_l(\cS)&=\{a\in \cS\mid (a\circ b)\circ c=a\circ (b\circ c) \text{ for all } b, c\in \cS\}, \\
N_m(\cS)&=\{b\in \cS\mid (a\circ b)\circ c=a\circ (b\circ c) \text{ for all } a, c\in \cS\}, \\
N_r(\cS)&=\{c\in \cS\mid (a\circ b)\circ c=a\circ (b\circ c) \text{ for all } a, b\in \cS\},
\end{align*}
and its \textit{center} $Z(\cS)$, which consists of the elements of $N_l(\cS)\cap N_m(\cS)\cap N_r(\cS)$ commuting with all elements of $\cS$.
These are finite fields, and $\cS$ is a vector space over each of them. If $\F_q\subseteq Z(\cS)$, then $\cS$ is an algebra over $\F_q$, and we call
$$
\left(\dim \cS;\ \dim N_l(\cS), \dim N_m(\cS), \dim N_r(\cS);\ \dim Z(\cS)\right),
$$
where the dimensions are over $\F_q$, the \textit{nuclear parameters} of $\cS$. All semifields constructed in this paper have center equal to $\F_q$,
i.e., their nuclear parameters have $\dim Z(\cS)=1$.

The natural equivalence relation on semifields is isotopy, which corresponds to the isomorphism of the associated projective planes.
The nuclear parameters are invariants of isotopy. Moreover, by a construction of Knuth \cite{Knuth}, every semifield belongs to a set of
at most six isotopy classes, its \textit{Knuth orbit}, and the nuclear parameters $(N; a, b, c; z)$ of the semifields in the Knuth orbit are obtained
by permuting $(a, b, c)$. Hence, if the multiset $\{a, b, c\}$ of a semifield with center $\F_q$ and dimension $N$ is different from the multisets of the
known semifields with the same center and dimension, then this semifield is not isotopic to any semifield in the Knuth orbit of a known one.
This is the usual way of showing that a construction of semifields is new.

Many constructions of finite semifields are known; see the surveys \cite{LP}, \cite{MarPol}, \cite{SheekeySurvey}. The purpose of this paper is
to give a method for constructing semifields which is based on the theory of Drinfeld modules, and to use it to construct semifields with
new nuclear parameters.

%----------------------------------------------------------------------
\subsection{The method}\label{ssIntroMethod}
Let $k=\F_{q^n}$ and let $R=\twist{k}$ be the ring of twisted polynomials $\sum_{i}u_i\tau^i$ with coefficients in $k$,
where $\tau a=a^q\tau$ for $a\in k$. The element $\pi\colonequals \tau^n$ lies in the center of $R$. Let $A=\F_q[T]$, and let
$$
\phi\colon A\To R, \qquad T\longmapsto \phi_T=\pi,
$$
which is a Drinfeld module of rank $n$ over $k$ with $\End(\phi)=R$. Through $\phi$, the algebraic closure $\overline{k}$ becomes an $A$-module,
on which $T$ acts as $x\mapsto x^{q^n}$. Let $\fp\neq T$ be a monic irreducible polynomial in $A$ of degree $d$. Its torsion module
$\phi[\fp]=\ker \fp(\pi)\subset \overline{k}$ is a vector space of dimension $n$ over $\F_\fp=A/\fp\cong \F_{q^d}$, and the action of $R$ on
$\phi[\fp]$ gives an isomorphism
$$
R/R\fp(\pi)\xrightarrow{\ \sim\ }\End_{\F_\fp}(\phi[\fp])\cong \Mat_n(\F_{q^d}).
$$
If $\cM\subset R$ is an $\F_q$-subspace of dimension $nd$ whose nonzero elements act invertibly on $\phi[\fp]$, then the image of $\cM$ is a
spread set, and it defines a semifield of order $q^{nd}$, unique up to isotopy. This is a special case of the construction of rank-metric codes from
Drinfeld modules in \cite{MP}. For example, a nonzero $u\in R$ of $\tau$-degree less than $d$ acts invertibly on $\phi[\fp]$ simply because it has too few roots,
and $\cM=\{u\in R\mid \deg_\tau(u)<d\}$ gives the cyclic semifields of Petit \cite{Petit}.

To obtain other semifields one has to use elements of degree at least $d$, and then counting roots is not enough. Our idea is to use more
of the structure of the kernel. Since $u\in R$ commutes with $\phi_T$, the kernel $\ker(u)\subset \overline{k}$ is an $A$-submodule.
If the constant term $u_0$ of $u$ is nonzero, then $\ker(u)$ has dimension $s=\deg_\tau(u)$ over $\F_q$, and we denote by
$\chi_u\in \F_q[T]$ the characteristic polynomial of $\pi$ acting on it. This polynomial can be computed from the coefficients of $u$:
the ring $R$ is a free module of rank $n$ over $k[\pi]\cong k[T]$, and if $U\in \Mat_n(k[T])$ is the matrix of the right multiplication
by $u$, then (Proposition \ref{propDet})
$$
\det(U)=(-1)^{s(n+1)}\Nr_{k/\F_q}(u_s)\cdot \chi_u(T).
$$
Now suppose that $u$ has degree $d+\delta$ with $0\leq \delta<d$ and does not act invertibly on $\phi[\fp]$. Then
$$
\ker(u)=V_u\oplus V_u',
$$
where $V_u=\ker(u)\cap \phi[\fp]$ is a line over $\F_\fp$, and $V_u'$, which we call the \textit{residual kernel} of $u$, is a $\pi$-stable $\F_q$-subspace of
dimension $\delta$ (Proposition \ref{propRes}). On $V_u$ the operator $\pi$ acts as multiplication by $T\bmod \fp$. About $V_u'$ we know nothing
a priori, but the determinant of $\pi$ on $V_u'$ is given by $u_0$ and $u_{d+\delta}$, the traces of $\pi$ and $\pi^{-1}$ on $V_u'$ are given
by a few coefficients at the two ends of $u$, and the eigenvalues of $\pi$ on $V_u'$ which lie in $\F_q$ are detected by the action of $u$
on the torsion modules $\phi[T-\mu]$, $\mu\in \F_q^\times$. A space $\cM$ is then designed so that these data are contradictory for each of its elements:
\begin{itemize}
\item $\delta=0$. There is no residual kernel, and a twist $u_d=\eta u_0$ contradicts the value of $\det(\pi\mid \ker u)$. This is the mechanism
behind the semifields of Sheekey \cite{Sheekey}; see Theorem \ref{thmSheekey}.
\item $\delta=1$. The residual kernel is an $\F_q$-line, and a twist $u_{d+1}=\eta u_0$ forces $\pi$ to act on it by a constant
$\mu\in \F_q^\times$ depending only on $\eta$ and $\fp$. A second condition makes it impossible for $u$ to have a one-dimensional kernel on
$\phi[T-\mu]$ (Theorems \ref{thmIntroA} and \ref{thmIntroB} below).
\item $\delta=2$. The residual kernel is a plane, and one uses that $\Tr(P)=\det(P)\Tr(P^{-1})$ for an invertible $2\times 2$ matrix $P$.
This is the mechanism behind the semifields of order $q^9$ constructed in \cite[\S 5]{MP}; see Theorem \ref{thmN3}(2).
\end{itemize}
The new results of this paper concern the case $\delta=1$.

%----------------------------------------------------------------------
\subsection{Main results}\label{ssIntroResults}
We write $\fp=T^d+\fp_{d-1}T^{d-1}+\cdots+\fp_1T+\fp_0$. The first of the following two theorems is a special case of Theorem \ref{thmN2},
and the second is Theorem \ref{thmN4}.

\begin{thmintro}\label{thmIntroA}
Let $n=2$, let $d\geq 4$ be even, and let $\fp\in \F_q[T]$ be a monic irreducible polynomial of degree $d$. Then the nonzero elements of
$$
\cM=\left\{u=\sum_{i=0}^{d+1}u_i\tau^i\in \twist{\F_{q^2}}\ \middle|\ u_{d+1}=u_0, \quad \sum_{i=0}^{d/2}u_{2i+1}\,\fp_0^{-i}=0\right\}
$$
act invertibly on $\phi[\fp]$, and $\cM$ defines a semifield of order $q^{2d}$ with nuclear parameters $(2d; 2, 1, d; 1)$.
\end{thmintro}

\begin{thmintro}\label{thmIntroB}
Let $n=4$, let $\fp=T^2+\fp_1T+\fp_0\in \F_q[T]$ be a monic irreducible polynomial of degree $2$, and let $e\in \F_q^\times$ with
$\fp_0^3e^8\neq 1$. Then the nonzero elements of
$$
\cM=k\,(1+e\tau^3)\oplus k\,(\tau+\fp_0e^3\tau^2)\subset \twist{\F_{q^4}}
$$
act invertibly on $\phi[\fp]$, and $\cM$ defines a semifield of order $q^{8}$ with nuclear parameters $(8; 4, 1, 2; 1)$.
\end{thmintro}

Thus, for every prime power $q$ and every even $d\geq 4$, there are semifields with center $\F_q$ whose left, middle and right nuclei have
orders $q^2$, $q$, $q^d$. Theorem \ref{thmIntroA} holds for every prime $\fp$ of degree $d$. In Theorem \ref{thmIntroB}, an element $e$ as required
exists for every prime of degree $2$ if $q\notin\{2, 3, 5, 9\}$, and for the primes with $\fp_0\neq 1$ if $q\in\{3, 5, 9\}$. In both theorems the
elements of $\cM$ have degree at most $d+1$. More generally, Theorem \ref{thmN2}, of which Theorem \ref{thmIntroA} is a special case, gives semifields of order $q^{2d}$ with center $\F_q$ for every $d\geq 2$. For odd $d\geq 5$ their
nuclear parameters are $(2d; 2, 2, d; 1)$ or $(2d; 2, 1, d; 1)$, which are those of known semifields (Remark \ref{remOdd}).

To the best of our knowledge, the multiset $\{1,2,d\}$, for even $d\geq 4$ and dimension $2d$, is not realized by the nuclear parameters
of the known families of semifields with center $\F_q$; see Section \ref{secNovelty} for a comparison with these families. In dimension $8$
both theorems give the multiset $\{1,2,4\}$, with the nuclei in a different order. For $q=3$ we show by computer that the semifields of
Theorem \ref{thmIntroB} do not lie in the Knuth orbits of the semifields of Theorem \ref{thmIntroA}, or more generally of Theorem \ref{thmN2}, with $d=4$ (Example \ref{exFurther}).
In Section \ref{secComp} we also give an example with the multiset $\{2, 3, 4\}$ in dimension $12$ for $q=2$.

%----------------------------------------------------------------------
\subsection{Drinfeld modules and skew polynomial rings}\label{ssIntroDict}
The ring $R$ is the skew polynomial ring $k[x;\sigma]$, where $\sigma$ is the $q$-Frobenius automorphism of $k$, its center is $\F_q[x^n]$, and
the quotient $R/R\fp(x^n)\cong \Mat_n(\F_{q^d})$ is the setting of the constructions of Petit \cite{Petit}, Sheekey \cite{Sheekey} and
Lobillo, Santonastaso and Sheekey \cite{LSS}. In this language, if $\theta$ denotes the image of $x^n$ in the center $\F_q[x^n]/(\fp(x^n))\cong \F_{q^d}$
of $R/R\fp(x^n)$, then $\det(U)(\theta)$ is the reduced norm of the image of $u$ in $R/R\fp(x^n)$.
Thus all statements of this paper can be formulated without Drinfeld modules, and the paper can be read without any knowledge of their theory:
the facts that we need are proved in Sections \ref{secPrelim} and \ref{secKernel}.

What Drinfeld modules contribute is the following. The reduced norm of $u$ detects only whether $\fp$ divides $\chi_u$. The residual kernel uses
the cofactor $\chi_u/\fp$, i.e., the action of $\pi$ on the rest of $\ker(u)$, and for this the interpretation of $\det(U)$ as the characteristic
polynomial of $\pi$ on $\ker(u)$ (Proposition \ref{propDet}) is essential. The ring $R$ is the endomorphism ring of $\phi$, so it acts on the torsion
modules $\phi[\fq]$ of all primes $\fq$ simultaneously, and the kernel of an endomorphism is an $A$-module whose structure is related
to the action of the endomorphism on the motive of $\phi$. This relation is an instance of a duality between a Drinfeld module and its
endomorphisms, which holds for arbitrary Drinfeld modules; see \cite[\S 3]{MP}. From this point of view it is natural to study an element
which is singular on $\phi[\fp]$ through its action on a different torsion module $\phi[T-\mu]$, which is the key step in the proofs
of Theorems \ref{thmIntroA} and \ref{thmIntroB}.

This paper is a continuation of \cite{MP}, where the construction of rank-metric codes from Drinfeld modules was introduced.
In that paper, Sheekey's maximum rank distance codes were treated from this point of view, and, as a proof of concept, semifields of order $q^9$
with nuclear parameters $(9; 3, 1, 3; 1)$ were constructed; to the best of our knowledge, these nuclear parameters are also not realized by the
previously known families.
The residual kernel isolates the mechanism behind both results. Sheekey's semifields are the case $\delta=0$ of the list in $\S$\ref{ssIntroMethod},
and the semifields of order $q^9$ of \cite{MP} are obtained from residual kernels of dimension two and, for a second family, of dimension one.
We explain this in Theorems \ref{thmSheekey} and \ref{thmN3}.

%----------------------------------------------------------------------
\subsection{Organization} In Section \ref{secPrelim} we recall the correspondence between semifields and spread sets, which we
call semifield codes, and the nuclear parameters, and we collect the basic facts about $\phi$ and the algebra $R/R\fp(\pi)$.
In Section \ref{secKernel} we compute the characteristic polynomial of $\pi$ on the kernel of an endomorphism, and we introduce
the residual kernel. Section \ref{secOne} contains the main results, which concern residual kernels of dimension one.
Section \ref{secComp} contains the computer calculations, and Section \ref{secNovelty} the comparison with the known families of semifields.

%======================================================================
\section{Preliminaries}\label{secPrelim}

Throughout the paper, $n\geq 1$ is an integer and $k=\F_{q^n}$. We write $N=\Nr_{k/\F_q}$ and $\Tr=\Tr_{k/\F_q}$
for the norm and the trace of $k$ over $\F_q$.

\subsection{Semifield codes and nuclear parameters}\label{ssNP}
Let $V$ be a vector space over $\F_q$ of finite dimension.

\begin{defn}\label{defSFcode}
A \textit{semifield code} in $\End_{\F_q}(V)$ is an $\F_q$-subspace $\cC\subseteq \End_{\F_q}(V)$ such that $\dim_{\F_q}\cC=\dim_{\F_q}V$
and every nonzero element of $\cC$ is invertible.
\end{defn}

After a choice of a basis of $V$, the semifield codes are the $\F_q$-linear maximum rank distance codes in $\Mat_N(\F_q)$, $N=\dim_{\F_q} V$,
with minimum distance $N$ \cite{Delsarte}, \cite[Prop. 1]{Sheekey}; they are also called \textit{spread sets}. The terminology
``semifield code'' is not standard.

If $\cS$ is a semifield with $\F_q\subseteq Z(\cS)$, then the left multiplications $b\mapsto a\circ b$, $a\in \cS$, form a semifield code
in $\End_{\F_q}(\cS)$ containing the identity. Conversely, let $\cC\subseteq \End_{\F_q}(V)$ be a semifield code containing the identity,
and let $0\neq e\in V$. The map $\cC\to V$, $X\mapsto X(e)$, is an isomorphism of $\F_q$-vector spaces; for $a\in V$ let $X_a\in \cC$
be the element with $X_a(e)=a$. Then $a\circ b\colonequals X_a(b)$ makes $V$ into a semifield with identity $e$, whose code of left multiplications is $\cC$.
Two semifield codes $\cC, \cC'\subseteq \End_{\F_q}(V)$ are \textit{equivalent} if, after a choice of a basis of $V$,
$\cC'=\{AX^\rho B\mid X\in \cC\}$ for some invertible matrices $A, B$ and some $\rho\in \Aut(\F_q)$ acting on the entries \cite[\S 2.5]{Sheekey}.
Two semifields are isotopic if and only if their semifield codes are equivalent \cite[\S 2.4]{Sheekey}. If $\cC$ is a semifield code and
$0\neq X\in \cC$, then $\cC X^{-1}$ is an equivalent semifield code containing the identity. Thus every semifield code defines a semifield,
which is unique up to isotopy.

\begin{defn}\label{defNPq} Let $\cC\subseteq \End_{\F_q}(V)$ be an $\F_q$-subspace. Following \cite[Def. 2]{Sheekey}, define
	the \textit{left and right idealizers, the centralizer, and the center} of $\cC$ by
	\begin{align*}
		I_l(\cC) &=\{f\in \End_{\F_q}(V)\mid f\cC\subseteq \cC\},\\
		I_r(\cC) &=\{f\in \End_{\F_q}(V)\mid \cC f\subseteq \cC\},\\
		C(\cC) &=\{f\in \End_{\F_q}(V)\mid Xf=fX \text{ for all }X\in \cC\},\\
		Z(\cC) &=I_l(\cC)\cap C(\cC).
	\end{align*}
	If $\cC$ is a semifield code containing the identity, then each of these sets is a finite field containing $\F_q$ \cite[p. 436]{Sheekey}, and the
	\textit{nuclear parameters} of $\cC$ are
	\[
	(\dim_{\F_q}\cC;\ \dim_{\F_q} I_l(\cC), \dim_{\F_q} I_r(\cC), \dim_{\F_q} C(\cC);\ \dim_{\F_q} Z(\cC)).
	\]
	For an arbitrary semifield code $\cC$, the nuclear parameters of $\cC$ are defined to be those of $\cC X^{-1}$, where $X$ is a nonzero element of $\cC$.
\end{defn}

If $\cS$ is the semifield corresponding to a semifield code $\cC$ containing the identity, then $I_l(\cC)$, $I_r(\cC)$, $C(\cC)$, $Z(\cC)$ are isomorphic to the
left nucleus, the middle nucleus, the right nucleus, and the center of $\cS$, respectively; see \cite[Prop. 5]{Sheekey} and \cite{MarPol}.
Hence the nuclear parameters of $\cC$ are the nuclear parameters of $\cS$ defined in $\S$\ref{ssIntroSF}.
By \cite[Prop. 4]{Sheekey}, equivalent semifield codes containing the identity have the same nuclear parameters. Since the codes $\cC X^{-1}$ contain the
identity and are equivalent to $\cC$, the nuclear parameters of an arbitrary semifield code do not depend on the choice of $X$, and equivalent semifield codes
have the same nuclear parameters. Note that if $1\in \cC$, then $I_l(\cC)$ and $I_r(\cC)$ are contained in $\cC$.

%----------------------------------------------------------------------
\subsection{The Drinfeld module $\phi_T=\tau^n$}\label{ssDM}
Let $R=\twist{k}$ be the twisted polynomial ring, i.e., the set of polynomials $u=\sum_{i=0}^s u_i\tau^i$, $u_i\in k$, with the usual
addition and the multiplication determined by $\tau a=a^q\tau$ for $a\in k$. We write $\deg_\tau(u)=s$ if $u_s\neq 0$, and call $u_0$ the
constant term of $u$. The ring $R$ has no zero-divisors and has a right division algorithm: for $u, w\in R$ with $w\neq 0$ there are unique
$g, e\in R$ with $u=gw+e$ and $e=0$ or $\deg_\tau(e)<\deg_\tau(w)$. The ring $R$ acts on the algebraic closure $\overline{k}$ of $k$ by
$u(x)=\sum_i u_ix^{q^i}$, and
$$
\ker(u)=\{x\in \overline{k}\mid u(x)=0\}
$$
is an $\F_q$-vector space. If $u_0\neq 0$, then the polynomial $u(x)$ is separable, so $\dim_{\F_q}\ker(u)=\deg_\tau(u)$. In general, a nonzero $u$
has at most $q^{\deg_\tau(u)}$ roots.

Let $\pi\colonequals \tau^n$. Since $\pi a=a^{q^n}\pi=a\pi$ for $a\in k$, the element $\pi$ lies in the center of $R$. Let $A=\F_q[T]$, and let
$\phi\colon A\to R$ be the homomorphism of $\F_q$-algebras with $\phi_T=\pi$, so that $\phi_a=a(\pi)$ for $a\in A$. This is a Drinfeld
module of rank $n$ over $k$; see \cite{PapikianGTM} for the general theory, which we will not use. Through $\phi$, the field $\overline{k}$
becomes an $A$-module, on which $T$ acts as $\pi$. Since every $u\in R$ commutes with $\pi$, the ring $R$ acts on $\overline{k}$ by endomorphisms
of this $A$-module (in fact, $R=\End(\phi)$), and $\ker(u)$ is an $A$-submodule of $\overline{k}$.

The \textit{primes} of $A$ are the monic irreducible polynomials. For a prime $\fq\neq T$ of degree $e$, let
$$
\F_\fq\colonequals A/\fq A\cong \F_{q^e}, \qquad \phi[\fq]\colonequals \ker \fq(\pi).
$$
Since $\fq(0)\neq 0$, the twisted polynomial $\fq(\pi)$ has nonzero constant term and degree $ne$, so $\phi[\fq]$ has $q^{ne}$ elements.
It is an $A$-module annihilated by $\fq$, hence a vector space over $\F_\fq$, of dimension $n$. Every $u\in R$ maps $\phi[\fq]$ to itself,
and acts on it $\F_\fq$-linearly. We say that $u$ \textit{acts invertibly on} $\phi[\fq]$ if this linear map is invertible, i.e., if
$\ker(u)\cap \phi[\fq]=0$.

For the rest of the paper we fix a prime
$$
\fp=T^d+\fp_{d-1}T^{d-1}+\cdots+\fp_1T+\fp_0\in A, \qquad \fp\neq T,
$$
of degree $d\geq 1$, and we denote by $\theta$ the image of $T$ in $\F_\fp$, so that $\F_\fp=\F_q[\theta]$ and $\pi$ acts on $\phi[\fp]$ as
multiplication by $\theta$. Note that $\fp_0\neq 0$. Let
$$
\iota_\fp\colon R\To \End_{\F_\fp}(\phi[\fp])\cong \Mat_n(\F_\fp)
$$
be the homomorphism given by the action of $R$ on $\phi[\fp]$, and for $0\neq u\in R$ let
$$
V_u\colonequals \ker(u)\cap \phi[\fp]=\ker \iota_\fp(u),
$$
which is an $\F_\fp$-subspace of $\phi[\fp]$.

\begin{lem}\label{lemRp}
The kernel of $\iota_\fp$ is the two-sided ideal $R\fp(\pi)$, and $\iota_\fp$ induces an isomorphism of $\F_q$-algebras
\begin{equation}\label{eq_ipquat}
R_\fp\colonequals R/R\fp(\pi)\xrightarrow{\ \sim\ } \End_{\F_\fp}(\phi[\fp])\cong \Mat_n(\F_\fp).
\end{equation}
Every element of $R_\fp$ has a unique representative in $R$ of $\tau$-degree less than $nd$.
\end{lem}
\begin{proof}
Let $u\in R$ and write $u=g\fp(\pi)+e$ with $e=0$ or $\deg_\tau(e)<nd$. Then $u$ and $e$ have the same action on $\phi[\fp]$. If $u$ acts as zero, then
$e$ vanishes on the $q^{nd}$ elements of $\phi[\fp]$, so $e=0$. Hence $\ker(\iota_\fp)=R\fp(\pi)$, and the last claim also follows. Since
$R_\fp$ and $\End_{\F_\fp}(\phi[\fp])$ both have dimension $n^2d$ over $\F_q$, the injective map \eqref{eq_ipquat} is an isomorphism.
\end{proof}

By Lemma \ref{lemRp} and Definition \ref{defSFcode}, if $\cM\subset R$ is an $\F_q$-subspace such that
\begin{equation}\label{eqSFdim}
\dim_{\F_q}\cM=nd \quad \text{and every nonzero } u\in \cM \text{ acts invertibly on } \phi[\fp],
\end{equation}
then $\iota_\fp$ is injective on $\cM$ and $\iota_\fp(\cM)$ is a semifield code in $\End_{\F_q}(\phi[\fp])$; here $\phi[\fp]$ is considered
as an $\F_q$-vector space of dimension $nd$. By construction, this code consists of $\F_\fp$-linear maps, but it is in general not an $\F_\fp$-subspace of
$\End_{\F_\fp}(\phi[\fp])$. With abuse of terminology, we will say that $\cM$ itself is a semifield code, and we will speak of the
nuclear parameters of $\cM$. We also use the same terminology for the subspaces of $R_\fp$.

\begin{lem}\label{lemSmall}
Let $0\neq u\in R$ and write $u=u'\tau^j$, where $u'$ has nonzero constant term. If $\deg_\tau(u')<d$, then $u$ acts invertibly on $\phi[\fp]$.
\end{lem}
\begin{proof}
The element $\tau$ commutes with $\pi$, so it maps $\phi[\fp]$ to itself, and it is injective on $\overline{k}$. Hence $\tau$ acts invertibly on
$\phi[\fp]$. If $0\neq x\in V_{u'}$, then $\ker(u')$ contains $\F_\fp x$, which has $q^d$ elements, whereas $u'$ has at most $q^{\deg_\tau(u')}<q^d$ roots.
Hence $V_{u'}=0$.
\end{proof}

\begin{example}\label{exPetit}
By Lemma \ref{lemSmall}, the space $\cM=\{u\in R\mid \deg_\tau(u)<d\}$ satisfies \eqref{eqSFdim}. The corresponding semifields are the
\textit{cyclic semifields} of Petit \cite{Petit}; for $n, d\geq 2$ their nuclear parameters are $(nd; n, n, d; 1)$ \cite[\S 3.1]{Sheekey}.
\end{example}

%----------------------------------------------------------------------
\subsection{The algebra $R_\fp$}\label{ssRp}
For $f=\sum_j c_jT^j\in k[T]$ we write $f(\pi)=\sum_jc_j\pi^j\in R$ and $f^{(q^i)}=\sum_jc_j^{q^i}T^j$, so that $\tau^if(\pi)=f^{(q^i)}(\pi)\tau^i$.
Every $u=\sum_j u_j\tau^j\in R$ can be written uniquely as
\begin{equation}\label{eqCoord}
u=f_0(\pi)+f_1(\pi)\tau+\cdots+f_{n-1}(\pi)\tau^{n-1}, \qquad f_i=\sum_{j\geq 0}u_{nj+i}T^j\in k[T].
\end{equation}
Indeed, if $j=nm+i$ with $0\leq i\leq n-1$, then $u_j\tau^j=u_j\pi^m\tau^i$, because $\tau^n=\pi$, and collecting the terms with the same $i$
gives \eqref{eqCoord}. The expression is unique, because the $\tau$-degrees of the nonzero terms of $f_i(\pi)\tau^i$ are congruent to $i$ modulo $n$.
Thus $R$ is a free left module of rank $n$ over the commutative ring $k[\pi]$, with basis $1, \tau, \dots, \tau^{n-1}$, and $f_0, \dots, f_{n-1}$
are the coordinates of $u$ in this basis. We identify $k[\pi]$ with $k[T]$ via $\pi\mapsto T$. In the language of Drinfeld modules, $R$ with this
structure of a $k[T]$-module, where $k$ acts by left multiplication and $T$ by multiplication by $\pi=\phi_T$, is the motive $M_\phi$ of $\phi$
\cite{Anderson}, \cite[\S 3.4]{PapikianGTM}. For $u\in R$, the right multiplication $m\mapsto mu$ is an endomorphism of $M_\phi$; this is used in
Section \ref{secKernel}.

Let $k_\fp$ be the image of $k[\pi]$ in $R_\fp$. Then
$k_\fp=k[\theta]\cong k[T]/(\fp)\cong k\otimes_{\F_q}\F_\fp$, and
$$
R_\fp=\bigoplus_{i=0}^{n-1}k_\fp\tau^i, \qquad \tau^n=\theta, \qquad \tau c=\sigma(c)\tau \quad \text{for } c\in k_\fp,
$$
where $\sigma$ is the automorphism of $k_\fp$ which raises the coefficients of a polynomial in $\theta$ to the $q$-th power.
In terms of \eqref{eqCoord}, the image of $u$ in $R_\fp$ is $\sum_{i=0}^{n-1}f_i(\theta)\tau^i$. The fixed ring of $\sigma$ in $k_\fp$ is $\F_\fp=\F_q[\theta]$,
which, by \eqref{eq_ipquat}, is the center of $R_\fp$.

The spaces $\cM$ constructed in this paper are stable under left multiplication by $k$, and this property alone gives information
about two of the nuclei of the corresponding semifields.

\begin{lem}\label{lemNucHigher}
Let $\cM\subseteq R_\fp$ be a left $k$-subspace with $1\in \cM$, and assume that $\cM$ is a semifield code.
\begin{enumerate}
\item $k\subseteq I_l(\cM)\subseteq k_\fp$ and $\F_\fp\subseteq C(\cM)\subseteq k_\fp$.
\item If $d\mid n$, then $I_l(\cM)=k$. If $n\mid d$, then $C(\cM)=\F_\fp$.
\item If $I_l(\cM)=k$ and $C(\cM)=\F_\fp$, then $Z(\cM)=\F_q$.
\end{enumerate}
\end{lem}
\begin{proof}
(1) Let $\lambda$ be a generator of $k$ over $\F_q$. An element $\sum_{i}c_i\tau^i$ of $R_\fp$, $c_i\in k_\fp$, commutes with $\lambda$ if and only if
$c_i(\lambda-\lambda^{q^i})=0$ for all $i$, and $\lambda-\lambda^{q^i}\in k^\times$ for $0<i<n$. Hence the centralizer of $k$ in $R_\fp$ is $k_\fp$.
Since $1\in \cM$, we have $I_l(\cM)\subseteq \cM\subseteq R_\fp$ and $k\subseteq \cM$, and since $\cM$ is a left $k$-subspace, $k\subseteq I_l(\cM)$.
As $I_l(\cM)$ is a field containing $k$, its elements commute with $k$, so $I_l(\cM)\subseteq k_\fp$. Next, the elements of $\cM$ are
$\F_\fp$-linear, so $\F_\fp\subseteq C(\cM)$. As $C(\cM)$ is a field containing $\F_\fp$, its elements commute with $\F_\fp$, i.e., they are
$\F_\fp$-linear maps of $\phi[\fp]$, so $C(\cM)\subseteq R_\fp$ by \eqref{eq_ipquat}. The elements of $C(\cM)$ commute with $k\subseteq \cM$, hence $C(\cM)\subseteq k_\fp$.

(2) The ring $k_\fp\cong k\otimes_{\F_q}\F_\fp$ is a product of copies of the field with $q^{\ell}$ elements, where $\ell=\lcm(n,d)$. A subfield of $k_\fp$
embeds into one of the factors, so its degree over $\F_q$ is at most $\ell$. If $d\mid n$, then $\ell=n$ and a subfield containing $k$ is equal to $k$.
If $n\mid d$, then $\ell=d$ and a subfield containing $\F_\fp$ is equal to $\F_\fp$.

(3) We have $Z(\cM)=I_l(\cM)\cap C(\cM)=k\cap \F_\fp$. Since $\F_\fp$ is the center of $R_\fp$, an element $\lambda\in k$
lies in $\F_\fp$ if and only if it commutes with $\tau$. As $\tau\lambda-\lambda\tau=(\lambda^q-\lambda)\tau$ and $\tau$ is a unit of $R_\fp$,
this happens if and only if $\lambda\in \F_q$.
\end{proof}

%======================================================================
\section{The kernel of an endomorphism}\label{secKernel}

\subsection{The characteristic polynomial of $\pi$ on $\ker(u)$}\label{ssDet}
For $u\in R$, the right multiplication $m\mapsto mu$ is an endomorphism of $M_\phi$ ($\S$\ref{ssRp}). Let
$$
U=(U_{ij})_{0\leq i, j\leq n-1}\in \Mat_n(k[T])
$$
be its matrix with respect to the basis $1, \tau, \dots, \tau^{n-1}$, defined by $\tau^iu=\sum_{j}U_{ij}(\pi)\tau^j$. If $u=\sum_i f_i(\pi)\tau^i$ as in \eqref{eqCoord}, then
$\tau^iu=\sum_jf_j^{(q^i)}(\pi)\tau^{i+j}$ and $\tau^n=\pi$, so
\begin{equation}\label{eqUij}
U_{ij}=\begin{cases} f_{j-i}^{(q^i)} & \text{if } j\geq i, \\ T\cdot f_{n+j-i}^{(q^i)} & \text{if } j<i. \end{cases}
\end{equation}
For example, for $n=2$ and $n=3$ the matrix $U$ is, respectively,
\begin{equation}\label{eqU23}
\begin{bmatrix} f_0 & f_1 \\ Tf_1^{(q)} & f_0^{(q)}\end{bmatrix}, \qquad
\begin{bmatrix} f_0 & f_1 & f_2 \\ Tf_2^{(q)} & f_0^{(q)} & f_1^{(q)} \\ Tf_1^{(q^2)} & Tf_2^{(q^2)} & f_0^{(q^2)}\end{bmatrix}.
\end{equation}
The rows of $U$ are the coordinates of the elements $\tau^iu$, i.e., $U$ acts on row vectors of coordinates. Hence, if $w\in R$ has matrix $W$,
then $uw$ has matrix $UW$. The matrix of $\tau$ has the entry $1$ in the positions $(i, i+1)$, $0\leq i\leq n-2$,
the entry $T$ in the position $(n-1, 0)$, and zeros elsewhere, so its determinant is $(-1)^{n-1}T$.

Let $u\in R$ have nonzero constant term $u_0$, and let $s=\deg_\tau(u)$. Then $\ker(u)$ is an $\F_q$-vector space of dimension $s$,
and it is stable under $\pi$, because $\pi$ commutes with $u$. We denote by
$$
\chi_u(T)\in \F_q[T]
$$
the characteristic polynomial of $\pi$ acting on $\ker(u)$. It is monic of degree $s$.

\begin{prop}\label{propDet}
Let $u\in R$ with $u_0\neq 0$ and $s=\deg_\tau(u)$. Then
\begin{equation}\label{s4eqDet}
\det(U)=(-1)^{s(n+1)}N(u_s)\cdot \chi_u(T).
\end{equation}
\end{prop}
\begin{proof}
The left ideal $Ru$ is a $k[\pi]$-submodule of $R$, and $Q\colonequals R/Ru$ is the cokernel of the right multiplication by $u$. By the
division algorithm, $Q$ has dimension $s$ over $k$. Since $k[T]$ is a principal ideal domain and the right multiplication by $u$ is
injective, there are two bases of the $k[T]$-module $R$ with respect to which this map is given by a diagonal matrix with nonzero monic diagonal
entries $a_1, \dots, a_n\in k[T]$. Hence $\det(U)=c\cdot a_1\cdots a_n$ for some $c\in k^\times$, and $Q\cong \bigoplus_i k[T]/(a_i)$, so
$a_1\cdots a_n$ is the characteristic polynomial of the $k$-linear map of $Q$ given by the multiplication by $\pi$.

We claim that this characteristic polynomial is $\chi_u$. The $\overline{k}$-vector space $\overline{k}\otimes_kQ$ has the basis
$1\otimes \tau^i$, $0\leq i\leq s-1$, so its elements can be identified with the twisted polynomials $m=\sum_{i=0}^{s-1}c_i\tau^i$ with
coefficients $c_i\in \overline{k}$. Consider the $\overline{k}$-linear map
$$
\Phi\colon \overline{k}\otimes_kQ\To \Hom_{\F_q}(\ker(u), \overline{k}), \qquad c\otimes m\longmapsto \left(x\mapsto c\cdot m(x)\right),
$$
which is well-defined because the elements of $Ru$ vanish on $\ker(u)$. A nonzero $m=\sum_{i=0}^{s-1}c_i\tau^i$ has at most $q^{s-1}$ roots
in $\overline{k}$, so it does not vanish on $\ker(u)$, which has $q^s$ elements. Thus $\Phi$ is injective, and since both spaces have dimension $s$
over $\overline{k}$, it is an isomorphism. For $m\in R$ we have $(\pi m)(x)=(m\pi)(x)=m(\pi(x))$. Therefore $\Phi$ transforms the multiplication
by $\pi$ on $\overline{k}\otimes_k Q$ into the map $h\mapsto h\circ \pi$ on $\Hom_{\F_q}(\ker(u), \overline{k})$, which is the
transpose of $\pi|_{\ker(u)}$, extended to $\overline{k}$. This proves the claim.

It remains to show that $c=(-1)^{s(n+1)}N(u_s)$. Since $\chi_u$ is monic, $c$ is the leading coefficient of $\det(U)$. Write $s=an-b$ with
$0\leq b<n$, and let $w=u\tau^b=\sum_ig_i(\pi)\tau^i$, which has degree $an$. Then $g_0$ has degree $a$ and leading coefficient $u_s$,
and $\deg(g_i)\leq a-1$ for $i\geq 1$. By \eqref{eqUij} applied to $w$, all entries of the matrix $W$ of $w$ have degree at most $a$ in $T$, and the
matrix of the coefficients of $T^a$ of the entries of $W$ is lower triangular with diagonal entries $u_s^{q^i}$, $0\leq i\leq n-1$. Hence the coefficient
of $T^{an}$ in $\det(W)$ is $N(u_s)$. On the other hand, $\det(W)=\det(U)\cdot ((-1)^{n-1}T)^b$. Therefore the leading coefficient of $\det(U)$ is
$(-1)^{(n-1)b}N(u_s)$, and $(n-1)b\equiv (n+1)(an-b)\Mod{2}$.
\end{proof}

\begin{cor}\label{corKer}
Let $u\in R$ with $u_0\neq 0$ and $s=\deg_\tau(u)$.
\begin{enumerate}
\item We have
\begin{equation}\label{eqDetKer}
\det(\pi\mid \ker u)=(-1)^{sn}N(u_0/u_s).
\end{equation}
\item For a prime $\fq\neq T$ of $A$,
\begin{equation}\label{s4eqCrit}
u \text{ does not act invertibly on } \phi[\fq] \quad\Longleftrightarrow\quad \fq \mid \chi_u.
\end{equation}
\end{enumerate}
\end{cor}
\begin{proof}
(1) By \eqref{eqUij}, the reduction of $U$ modulo $T$ is upper triangular with diagonal entries $u_0^{q^i}$, $0\leq i\leq n-1$, so $\det(U)\equiv N(u_0)\Mod{T}$.
On the other hand, $\chi_u(0)=(-1)^s\det(\pi\mid \ker u)$. Now \eqref{eqDetKer} follows from \eqref{s4eqDet}.

(2) The space $\ker(u)\cap \phi[\fq]$ is the kernel of $\fq(\pi)$ acting on $\ker(u)$. Since $\fq$ is irreducible, this kernel is nonzero if and only
if $\fq$ divides the characteristic polynomial of $\pi$ on $\ker(u)$.
\end{proof}

Thus $\chi_u$, and in particular the set of primes $\fq$ for which $u$ does not act invertibly on $\phi[\fq]$, is computed by the determinant of an
explicit matrix. We will apply \eqref{s4eqCrit} to the prime $\fp$ and to the primes $T-\mu$ with $\mu\in \F_q^\times$. For the latter,
$$
\phi[T-\mu]=\ker(\pi-\mu)=\{w\in \overline{k}\mid w^{q^n}=\mu w\}
$$
is a vector space of dimension $1$ over $k$, and by Lemma \ref{lemRp} for the prime $T-\mu$ the ring $R$ acts on it through
$R/R(\pi-\mu)\cong \End_{\F_q}(\phi[T-\mu])\cong \Mat_n(\F_q)$. In terms of \eqref{eqCoord}, $u$ acts on $\phi[T-\mu]$ as
$f_0(\mu)+f_1(\mu)\tau+\cdots+f_{n-1}(\mu)\tau^{n-1}$. The space $\ker(u)\cap \phi[T-\mu]$ is at the same time the
eigenspace of $\pi$ on $\ker(u)$ for the eigenvalue $\mu$ and the kernel of $u$ acting on $\phi[T-\mu]$.

For later use we record the determinants of the matrices \eqref{eqU23}. For $f\in k[T]$ we put $N(f)=\prod_{i=0}^{n-1}f^{(q^i)}$ and
$\Tr(f)=\sum_{i=0}^{n-1}f^{(q^i)}$, which are elements of $\F_q[T]$. Then
\begin{align}
\label{eqDet2} \det(U)&=N(f_0)-T\cdot N(f_1) && (n=2), \\
\label{s4eqU} \det(U)&=N(f_0)+T\cdot N(f_1)+T^2\cdot N(f_2)-T\cdot\Tr\left(f_0\,f_1^{(q)}\,f_2^{(q^2)}\right) && (n=3).
\end{align}

%----------------------------------------------------------------------
\subsection{The residual kernel}\label{ssResKer}

\begin{prop}\label{propRes}
Let $u=u_0+u_1\tau+\cdots+u_s\tau^s\in R$ with $u_0\neq 0$ and $s=\deg_\tau(u)=d+\delta$, where $0\leq \delta<d$. Assume that $u$ does
not act invertibly on $\phi[\fp]$. Then:
\begin{enumerate}
\item[(a)] $V_u$ is a line over $\F_\fp$, and $\ker(u)=V_u\oplus V_u'$ for a unique $\pi$-stable $\F_q$-subspace $V_u'$ of dimension
$\delta$; explicitly, $V_u'=\fp(\pi)\ker(u)$. The polynomial $\fp$ does not divide the characteristic polynomial of $\pi$ acting on $V_u'$.
\item[(b)] $\det(\pi\mid V_u')=(-1)^{sn+d}\,\dfrac{N(u_0/u_s)}{\fp_0}$.
\item[(c)] $\Tr(\pi\mid V_u')=\Tr(\pi\mid \ker u)+\fp_{d-1}$ and $\Tr(\pi^{-1}\mid V_u')=\Tr(\pi^{-1}\mid \ker u)+\dfrac{\fp_1}{\fp_0}$.
\item[(d)] For $\mu\in \F_q^\times$ with $\fp(\mu)\neq 0$, the eigenspace of $\pi$ on $V_u'$ for the eigenvalue $\mu$ is $\ker(u)\cap\phi[T-\mu]$.
\end{enumerate}
\end{prop}
\begin{proof}
(a) By \eqref{s4eqCrit}, $\fp$ divides $\chi_u$. Write $\chi_u=\fp^a c$ with $a\geq 1$ and $\fp\nmid c$. The $\F_q[\pi]$-module $\ker(u)$
is the direct sum of its $\fp$-primary part, which has dimension $ad$ over $\F_q$, and a unique complement $V_u'$, on which $\pi$ has
characteristic polynomial $c$. Since $ad\leq s<2d$, we have $a=1$, so the $\fp$-primary part has dimension $d$. It contains $V_u$,
which is a nonzero $\F_\fp$-vector space and therefore has dimension at least $d$ over $\F_q$. Hence the $\fp$-primary part is $V_u$,
and $V_u$ is a line over $\F_\fp$. Finally, $\fp(\pi)$ is zero on $V_u$ and invertible on $V_u'$, so $\fp(\pi)\ker(u)=V_u'$.

(b), (c) On the $\F_\fp$-line $V_u$ the operator $\pi$ acts as multiplication by $\theta$. As an $\F_q$-linear map it has
determinant $\Nr_{\F_\fp/\F_q}(\theta)=(-1)^d\fp_0$ and trace $-\fp_{d-1}$, and its inverse has trace $-\fp_1/\fp_0$. Now use (a) and,
for (b), the formula \eqref{eqDetKer}.

(d) Since $\fp(\mu)\neq 0$, the element $\mu$ is not an eigenvalue of $\pi$ on $V_u$. Hence the eigenspace of $\pi$ on $\ker(u)$ for the
eigenvalue $\mu$, which is $\ker(u)\cap \phi[T-\mu]$, lies in $V_u'$.
\end{proof}

\begin{defn}
In the situation of Proposition \ref{propRes}, we call $V_u'$ the \textit{residual kernel} of $u$.
\end{defn}

The invariants of the residual kernel are explicit. The determinant in (b) depends only on the two extreme coefficients of $u$.
By \eqref{s4eqDet}, the traces of $\pi$ and of $\pi^{-1}$ on $\ker(u)$ in (c) are, up to explicit factors, the second highest and the second lowest
coefficients of $\det(U)$, and they depend on a few coefficients at the top and at the bottom of $u$.
Finally, by (d), the eigenvalues of $\pi$ on $V_u'$ which lie in $\F_q$ are detected by the action of $u$ on the one-dimensional $k$-vector spaces $\phi[T-\mu]$.

This suggests the following way of constructing semifield codes: find a subspace $\cM\subset R$ of dimension $nd$ whose elements have degree
at most $d+\delta$, and such that for each element of $\cM$ these invariants are contradictory. Then the nonzero elements of $\cM$
act invertibly on $\phi[\fp]$, so $\cM$ satisfies \eqref{eqSFdim}. The simplest case is $\delta=0$, where there is no residual kernel.

\begin{thm}[Sheekey {\cite[Thm. 7]{Sheekey}}]\label{thmSheekey}
Let $\eta\in k$ with $N(\eta)\cdot (-1)^{d(n-1)}\fp_0\neq 1$, and let
$$
\cM=\{u_0+u_1\tau+\cdots+u_d\tau^d\in R\mid u_d=\eta u_0\}.
$$
Then $\cM$ satisfies \eqref{eqSFdim}, i.e., $\cM$ is a semifield code.
\end{thm}
\begin{proof}
We have $\dim_{\F_q}\cM=nd$. Let $0\neq u\in \cM$, and suppose that $u$ does not act invertibly on $\phi[\fp]$.
By Lemma \ref{lemSmall}, $u_0\neq 0$ and $\deg_\tau(u)=d$; in particular, $\eta\neq 0$. By Proposition \ref{propRes} with $\delta=0$, we have $\ker(u)=V_u$, which is a line over $\F_\fp$,
so $\det(\pi\mid \ker u)=\Nr_{\F_\fp/\F_q}(\theta)=(-1)^d\fp_0$. By \eqref{eqDetKer}, this gives $N(u_0/u_d)=(-1)^{d(n-1)}\fp_0$, whereas $N(u_0/u_d)=N(\eta)^{-1}$,
a contradiction.
\end{proof}

\begin{rem}\label{remSheekey}
The space $\cM$ of Theorem \ref{thmSheekey} is the semifield code $S_{n,d,1}(\eta,\id,\fp)$ of \cite[Thm. 7]{Sheekey} for $\sigma=\Frob_q$, and for $\eta=0$ it is the code of
Example \ref{exPetit}. The same argument, with a twist $u_d=\eta\rho(u_0)$ for an automorphism $\rho$ of $k$ and with elements of degree at most
$dm$ whose kernel on $\phi[\fp]$ has dimension $m$ over $\F_\fp$, gives the maximum rank distance codes of \cite[Thm. 7]{Sheekey}; see \cite[Thm. 4.7]{MP}.
\end{rem}

%======================================================================
\section{Residual kernel of dimension one}\label{secOne}

In this section $d\geq 2$. For an element of degree $d+1$ which does not act invertibly on $\phi[\fp]$, the residual kernel is a
line over $\F_q$, on which $\pi$ acts by a scalar. A twist makes this scalar the same for all elements of the space $\cM$.

\begin{prop}\label{propR1}
Let $\eta\in k^\times$ and
$$
\mu\colonequals \frac{(-1)^{(d+1)n+d}}{N(\eta)\,\fp_0}\in \F_q^\times.
$$
Let $0\neq u\in R$ with $\deg_\tau(u)\leq d+1$ and $u_{d+1}=\eta u_0$. If $u$ does not act invertibly on $\phi[\fp]$, then $u_0\neq 0$
and $\ker(u)\cap \phi[T-\mu]$ has exactly $q$ elements.
\end{prop}
\begin{proof}
If $u_0=0$, then $u_{d+1}=0$ and $u=u'\tau^j$, where $u'$ has nonzero constant term and $\deg_\tau(u')\leq d-1$, which is excluded by Lemma \ref{lemSmall}. Hence
$u_0\neq 0$, $u_{d+1}\neq 0$, and Proposition \ref{propRes} applies with $\delta=1$. The residual kernel $V_u'$ is a line over $\F_q$, and by
Proposition \ref{propRes}(b) $\pi$ acts on it as multiplication by
$$
(-1)^{(d+1)n+d}\,\frac{N(u_0/u_{d+1})}{\fp_0}=\mu .
$$
Since $d\geq 2$, we have $\fp(\mu)\neq 0$, so $\ker(u)\cap \phi[T-\mu]=V_u'$ by Proposition \ref{propRes}(d).
\end{proof}

Thus a subspace of $\{u\in R\mid \deg_\tau(u)\leq d+1,\ u_{d+1}=\eta u_0\}$ of dimension $nd$ over $\F_q$ gives a semifield code as soon as
none of its elements has a kernel with exactly $q$ elements on the one-dimensional $k$-vector space $\phi[T-\mu]$. In the next two theorems
this is achieved by making $u$ act on $\phi[T-\mu]$ as the composition of a bijection and an $\F_{q^2}$-linear map.

\subsection{The case $n=2$}\label{ssN2}
Let $n=2$, so $k=\F_{q^2}$ and $\pi=\tau^2$. As in \eqref{eqCoord}, we write
$$
u=f_0(\pi)+f_1(\pi)\tau,\qquad f_0=\sum_iu_{2i}T^i,\quad f_1=\sum_iu_{2i+1}T^i,
$$
and we denote by $f_{i,j}$ the coefficient of $T^j$ in $f_i$.

\begin{thm}\label{thmN2}
Let $n=2$ and let $\fp$ be a prime of degree $d\geq 2$. Let $\eta\in k^\times$, put
$$
\mu\colonequals \frac{(-1)^d}{N(\eta)\,\fp_0}\in \F_q^\times,
$$
and let $(\alpha,\beta)\in k^2$ with $N(\alpha)\neq \mu N(\beta)$. Let
$$
\cM\colonequals\left\{u\in R\ \middle|\ \deg_\tau(u)\leq d+1,\quad u_{d+1}=\eta u_0,\quad \beta f_0(\mu)=\alpha f_1(\mu)\right\}.
$$
\begin{enumerate}
\item Every nonzero element of $\cM$ acts invertibly on $\phi[\fp]$ and $\dim_{\F_q}\cM=2d$, so the image of $\cM$ in
$\End_{\F_\fp}(\phi[\fp])\cong \Mat_2(\F_\fp)$ is a semifield code.
\item The nuclear parameters of this code are $(2d;2,m,d;1)$, where $m$ is the dimension over $\F_q$ of the middle nucleus of the corresponding semifield.
\item If $d\geq 4$ is even, then $m=1$, i.e., the nuclear parameters are $(2d;2,1,d;1)$.
\item If $d\geq 5$ is odd, then $m=2$ if $\alpha\beta=0$, and $m=1$ if $\alpha\beta\neq 0$.
\end{enumerate}
\end{thm}

The simplest case is $\eta=1$ and $(\alpha,\beta)=(1,0)$, which for even $d\geq 4$ is Theorem \ref{thmIntroA}. In this case the conditions defining $\cM$ are $u_{d+1}=u_0$ and
$\sum_iu_{2i+1}\mu^{i}=0$ with $\mu=(-1)^d\fp_0^{-1}$. For example, if $d=4$ and $\fp_0=1$, then
$$
\cM=k\tau^2\oplus k\tau^4\oplus k(\tau-\tau^3)\oplus k(1-\tau^3+\tau^5)
$$
for every $q$ and every such $\fp$.

\begin{proof}[Proof of (1)]
Let $0\neq u=f_0(\pi)+f_1(\pi)\tau\in \cM$, and suppose that $u$ does not act invertibly on $\phi[\fp]$. Since $n=2$, the constant $\mu$ is the one of
Proposition \ref{propR1}, so $W\colonequals\ker(u)\cap \phi[T-\mu]$ has exactly $q$ elements. The second condition defining $\cM$
says that $(f_0(\mu),f_1(\mu))=\lambda\cdot (\alpha,\beta)$ for some $\lambda\in k$. Hence $u$ acts on $\phi[T-\mu]$ as $\lambda\cdot(\alpha+\beta\tau)$.

The map $\alpha+\beta\tau$ is injective on $\phi[T-\mu]$. Indeed, let $0\neq w\in \phi[T-\mu]$ with $\alpha w+\beta w^q=0$. Then $\beta\neq 0$, since
otherwise $\alpha=0$ and $N(\alpha)=\mu N(\beta)$. So $w^q=-(\alpha/\beta)w$ and $w^{q^2}=N(\alpha/\beta)w$. On the other hand,
$w^{q^2}=\mu w$. Hence $N(\alpha)=\mu N(\beta)$, which is excluded.

Therefore $W=0$ if $\lambda\neq 0$, and $W=\phi[T-\mu]$ if $\lambda=0$. In both cases $\#W\neq q$, a contradiction.

The space $\cM$ is cut out of the $(d+2)$-dimensional $k$-vector space $\{u\in R\mid \deg_\tau(u)\leq d+1\}$ by two $k$-linear conditions. They are
independent, because the second one involves $u_1$ or $u_2$, and the first one does not. Hence $\dim_{\F_q}\cM=2d$. Finally, $\iota_\fp$ is
injective on $\cM$, because $d+1<2d$.
\end{proof}

\begin{proof}[Proof of (2)]
Write $d=2h+\varepsilon$ with $\varepsilon\in\{0,1\}$. For $j\geq 0$ let $k[T]_{\leq j}$ be the space of polynomials of degree at most $j$. For $u\in \cM$ we have
$f_0\in k[T]_{\leq h+\varepsilon}$ and $f_1\in k[T]_{\leq h}$, and the coefficient $u_{d+1}$ is $f_{1,h}$ if $d$ is even, and $f_{0,h+1}$ if $d$ is odd. The map $f\mapsto f(\theta)$
identifies $k[T]_{\leq d-1}$ with $k_\fp$, and $h+\varepsilon\leq d-1$, so the image of $\cM$ in $R_\fp=k_\fp\oplus k_\fp\tau$ is
$$
\left\{f_0(\theta)+f_1(\theta)\tau\ \middle|\ f_0\in k[T]_{\leq h+\varepsilon},\ f_1\in k[T]_{\leq h},\quad u_{d+1}=\eta f_{0,0},\quad \beta f_0(\mu)=\alpha f_1(\mu)\right\},
$$
which we again denote by $\cM$; here $u_{d+1}$ stands for $f_{1,h}$ or $f_{0,h+1}$, as above. Fix a nonzero $X\in \cM$. By Definition \ref{defNPq}, the nuclear parameters of $\cM$ are those of
$\cM X^{-1}\ni 1$, and
$$
I_l(\cM X^{-1})=\{a\in R_\fp\mid a\cM\subseteq \cM\}, \qquad I_r(\cM X^{-1})=X\cdot\{b\in R_\fp\mid \cM b\subseteq \cM\}\cdot X^{-1}.
$$
By Lemma \ref{lemNucHigher}(1), applied to $\cM X^{-1}$, we have $k\subseteq I_l(\cM X^{-1})\subseteq k_\fp$ and $\F_\fp\subseteq C(\cM X^{-1})\subseteq k_\fp$.
We show that $I_l(\cM X^{-1})=k$ and $C(\cM X^{-1})=\F_\fp$. Then $Z(\cM X^{-1})=\F_q$ by Lemma \ref{lemNucHigher}(3), which proves (2).

\emph{Centralizer.} If $d$ is even, then $n=2$ divides $d$, and $C(\cM X^{-1})=\F_\fp$ by Lemma \ref{lemNucHigher}(2). Let $d$ be odd. Then
$k_\fp\cong k\otimes_{\F_q}\F_\fp$ is a field. The elements of $\cM$ with $f_1=0$ form the $k$-subspace $\cM\cap k_\fp$, which is given by two linear conditions on
$f_0\in k[T]_{\leq h+1}$, one of which is $f_{0,h+1}=\eta f_{0,0}$. Hence
\begin{equation}\label{eqMkp}
1\leq h\leq \dim_k(\cM\cap k_\fp)\leq h+1<d=\dim_k\cM .
\end{equation}
Since the nuclear parameters do not depend on $X$, we may assume that $X\in \cM\cap k_\fp$; then $X$ is a unit of $k_\fp$. By \eqref{eqMkp} there is
$u=f_0(\theta)+f_1(\theta)\tau\in \cM$ with $f_1\neq 0$, and $uX^{-1}=f_0(\theta)X^{-1}+y\tau$ with $y=f_1(\theta)\sigma(X)^{-1}\neq 0$. An element $x\in k_\fp$
commutes with $uX^{-1}$ if and only if $y\sigma(x)=xy$, i.e., $\sigma(x)=x$. Hence $C(\cM X^{-1})\subseteq \F_\fp$.

\emph{Left idealizer.} The field $I\colonequals I_l(\cM X^{-1})$ satisfies $k\subseteq I\subseteq k_\fp$. If $d=2$, then $d$ divides $n$, and $I=k$ by Lemma \ref{lemNucHigher}(2).
If $d=3$, then $k_\fp$ is a field with $q^6$ elements, so $I=k$ or $I=k_\fp$. In the second case $\cM$ is a vector space over $k_\fp$ with $q^6$ elements, so
$\cM=k_\fp X'$ for any nonzero $X'\in \cM$. Taking a nonzero $X'\in \cM\cap k_\fp$, we get $\cM=k_\fp$, which contradicts \eqref{eqMkp}. Hence $I=k$.

Let $d\geq 4$, so that $h\geq 2$. Note that
\begin{equation}\label{eqElts}
\begin{aligned}
(\theta-\mu)w(\theta)\,\tau &\in \cM\quad \text{for all } w\in k[T]_{\leq h-2+\varepsilon},\\
\theta(\theta-\mu)w(\theta) &\in \cM\quad \text{for all } w\in k[T]_{\leq h-2},
\end{aligned}
\end{equation}
and that $\theta$ and $\theta-\mu$ are units of $k_\fp$. Let $a\in I$. Since $a\in k_\fp$, we have
$a(f_0(\theta)+f_1(\theta)\tau)=af_0(\theta)+af_1(\theta)\tau$. By \eqref{eqElts} with $w=1$, we have $a(\theta-\mu)\tau\in \cM$, so
$a(\theta-\mu)=c(\theta)$ for some $c\in k[T]_{\leq h}$. By \eqref{eqElts} with $w=T^{h-2+\varepsilon}$, we have $c(\theta)\theta^{h-2+\varepsilon}\tau\in \cM$. The polynomial
$cT^{h-2+\varepsilon}$ has degree at most $d-2$, so it is the polynomial $f_1$ of this element. Hence it has degree at most $h$, and if $d$ is even, then its coefficient of $T^h$
is zero, because $f_{1,h}=\eta f_{0,0}=0$. In both cases $\deg c\leq 1$.
Now $c(\theta)\tau\in \cM$ gives $\alpha c(\mu)=0$, and $\theta c(\theta)=a\theta(\theta-\mu)\in \cM$ gives $\beta \mu\, c(\mu)=0$. Since
$(\alpha, \beta)\neq (0,0)$, we get $c(\mu)=0$, so $c=c_1(T-\mu)$ with $c_1\in k$, and $a=c_1\in k$. Thus $I=k$.
\end{proof}

\begin{proof}[Proof of (3) and (4)]
Let $d\geq 4$. We keep the notation of the proof of (2), and we determine the elements $b\in R_\fp$ with $\cM b\subseteq \cM$.
Let $b=b_0+b_1\tau$ with $b_0,b_1\in k_\fp$ be such an element. For $w\in k[T]$ we have
\begin{align}
\label{eqUb1} (\theta-\mu)w(\theta)\tau\cdot b&=\theta(\theta-\mu)\sigma(b_1)w(\theta)+(\theta-\mu)\sigma(b_0)w(\theta)\tau, \\
\label{eqUb2} \theta(\theta-\mu)w(\theta)\cdot b&=\theta(\theta-\mu)b_0w(\theta)+\theta(\theta-\mu)b_1w(\theta)\tau,
\end{align}
and by \eqref{eqElts} these elements lie in $\cM$ for $w\in k[T]_{\leq h-2+\varepsilon}$ and for $w\in k[T]_{\leq h-2}$, respectively. Let $g_0, g_1\in k[T]_{\leq d-1}$ be the
polynomials with $g_0(\theta)=\theta(\theta-\mu)\sigma(b_1)$ and $g_1(\theta)=(\theta-\mu)\sigma(b_0)$. By \eqref{eqUb1} with $w=1$, we have
$g_0\in k[T]_{\leq h+\varepsilon}$ and $g_1\in k[T]_{\leq h}$. Hence the polynomials $g_0T^{h-2+\varepsilon}$ and $g_1T^{h-2+\varepsilon}$ have degree less than $d$, and by
\eqref{eqUb1} with $w=T^{h-2+\varepsilon}$ they lie in $k[T]_{\leq h+\varepsilon}$ and in $k[T]_{\leq h}$, respectively. Thus $\deg g_0\leq 2$ and $\deg g_1\leq 2-\varepsilon$.
Moreover, if $d$ is odd, then the condition $f_{0,h+1}=\eta f_{0,0}$ for this element says that the coefficient of $T^2$ in $g_0$ is zero. Therefore
$$
b_0=\frac{c_0(\theta)}{\theta-\mu}, \qquad b_1=\frac{c_1(\theta)}{\theta(\theta-\mu)}, \qquad \text{where } c_0\colonequals \sigma^{-1}(g_1),\ c_1\colonequals \sigma^{-1}(g_0)\in k[T]_{\leq 2-\varepsilon};
$$
here $\sigma$ acts on $k[T]$ through the coefficients. By \eqref{eqUb2} with $w=T^{h-2}$,
$$
\theta^{h-1}c_0(\theta)+\theta^{h-2}c_1(\theta)\tau\in \cM.
$$
The polynomials $T^{h-1}c_0$ and $T^{h-2}c_1$ have degree less than $d$. Let $d$ be even. Then the first one must have degree at most $h$, so $\deg c_0\leq 1$. Its constant term is zero,
because $h\geq 2$, so the condition $f_{1,h}=\eta f_{0,0}$ says that the coefficient of $T^h$ in $T^{h-2}c_1$ is zero, i.e., $\deg c_1\leq 1$. Thus $c_0$ and $c_1$ have
degree at most $1$ for every $d\geq 4$. The last condition defining $\cM$ gives, after division by $\mu^{h-2}$,
\begin{equation}\label{eqIr1}
\beta\mu\, c_0(\mu)=\alpha\, c_1(\mu).
\end{equation}
Next, by \eqref{eqUb1} with $w=1$,
$$
\sigma(c_1)(\theta)+\sigma(c_0)(\theta)\tau\in \cM.
$$
Since $\sigma(c_0)$ and $\sigma(c_1)$ have degree at most $1<h$, the coefficient $u_{d+1}$ of this element is zero, so the condition $u_{d+1}=\eta f_{0,0}$ says that the
constant term of $c_1$ is zero, i.e., $c_1=\nu T$ with $\nu\in k$.
The last condition defining $\cM$ gives $\beta\sigma(c_1(\mu))=\alpha\sigma(c_0(\mu))$. Put $\xi\colonequals c_0(\mu)$. Then this equation and \eqref{eqIr1} read
$$
\mu\,\sigma(\beta)\,\nu=\sigma(\alpha)\,\xi, \qquad \beta\,\xi=\alpha\,\nu.
$$
If $\alpha=0$ or $\beta=0$, these equations give $\xi=\nu=0$ at once. Otherwise $\nu=\beta\xi/\alpha$, and substituting into the first equation gives
$\left(\mu N(\beta)-N(\alpha)\right)\xi=0$, so again $\xi=\nu=0$. Therefore $c_1=0$ and $c_0=c\cdot (T-\mu)$ with $c\in k$, i.e., $b=c\in k$.

It remains to determine the elements $c\in k$ with $\cM c\subseteq \cM$. For $u=f_0(\theta)+f_1(\theta)\tau\in \cM$ we have $uc=f_0(\theta)c+f_1(\theta)\sigma(c)\tau$.

Let $d$ be even. The condition $f_{1,h}\sigma(c)=\eta f_{0,0}c$
for an element $u\in \cM$ with $f_{0,0}\neq 0$, for example $u=(1-\theta/\mu)+\eta(\theta^h-\mu^{h-1}\theta)\tau$, gives $\sigma(c)=c$. Hence
$\{b\in R_\fp\mid \cM b\subseteq \cM\}=\F_q$ and $I_r(\cM X^{-1})=\F_q$, which proves (3).

Let $d$ be odd. Then $uc$ satisfies the condition $f_{0,h+1}=\eta f_{0,0}$, so $uc\in \cM$ if and only if $\beta f_0(\mu)c=\alpha f_1(\mu)\sigma(c)$. If $\alpha\beta=0$, then
both sides of $\beta f_0(\mu)=\alpha f_1(\mu)$ are zero, so this holds for all $c\in k$. Hence $\{b\in R_\fp\mid \cM b\subseteq \cM\}=k$, and $I_r(\cM X^{-1})=XkX^{-1}$ has $q^2$ elements.
If $\alpha\beta\neq 0$, then $u=\theta+(\beta\mu/\alpha)\tau$ lies in $\cM$, and for this element the condition reads $\beta\mu c=\beta\mu\sigma(c)$, so $c\in \F_q$ and
$I_r(\cM X^{-1})=\F_q$. This proves (4).
\end{proof}

\begin{rem}\label{remExplicit}
For even $d$ the semifield code of Theorem \ref{thmN2} can be written explicitly as a set of matrices. In this case $\F_\fp$ contains a field
with $q^2$ elements, and we fix an embedding of fields $\xi\colon k\to \F_\fp$ over $\F_q$. For $f\in k[T]$ let $\widetilde{f}\in \F_\fp$ be the value
at $\theta$ of the polynomial obtained by applying $\xi$ to the coefficients of $f$. The field $k$ acts on $\phi[\fp]$ by $\F_\fp$-linear maps, so
$\phi[\fp]=W_0\oplus W_1$, where $W_i$ is the $\F_\fp$-subspace on which every $\lambda\in k$ acts as multiplication by $\xi(\lambda^{q^i})$. Since
$\tau\lambda=\lambda^q\tau$, the map $\tau$ interchanges $W_0$ and $W_1$, so both are lines over $\F_\fp$. Let $0\neq e_0\in W_0$ and $e_1=\tau e_0$. Then
$\tau e_1=\pi e_0=\theta e_0$, and with respect to the basis $e_0, e_1$ of $\phi[\fp]$ the element $u=f_0(\pi)+f_1(\pi)\tau$ acts by the matrix
$$
\begin{bmatrix} \widetilde{f_0} & \theta\,\widetilde{f_1} \\[2pt] \widetilde{f_1^{(q)}} & \widetilde{f_0^{(q)}}\end{bmatrix}\in \Mat_2(\F_\fp).
$$
The semifield code of Theorem \ref{thmN2} is the set of these matrices, where $f_0, f_1\in k[T]$ run over the polynomials of degree at most $d/2$
with $f_{1,d/2}=\eta f_{0,0}$ and $\beta f_0(\mu)=\alpha f_1(\mu)$. The determinant of the above matrix is the value at $\theta$ of $N(f_0)-T\cdot N(f_1)$;
cf. \eqref{eqDet2}. By Lemma \ref{lemNucHigher}(2), the corresponding semifields are two-dimensional over their right nucleus, which is isomorphic to
$\F_\fp\cong \F_{q^d}$, and the above is a description of their spread sets in $\Mat_2(\F_{q^d})$.
\end{rem}

\begin{rem}\label{remOdd}
For odd $d\geq 5$ both nuclear parameters of Theorem \ref{thmN2}(4) occur among the known semifields: $(2d; 2, 2, d; 1)$ are the nuclear parameters of the
cyclic semifields of Example \ref{exPetit}, and $(2d; 2, 1, d; 1)$ are, for odd $d$, those of the semifields of Theorem \ref{thmSheekey} with $\eta\neq 0$;
see \cite[\S 4.2]{Sheekey}. Thus for odd $d$ the nuclear parameters do not distinguish the semifields of Theorem \ref{thmN2} from the known ones, and we do not
know whether they are isotopic to known semifields. For $d=3$, a computer calculation for $q\in\{2, 3\}$, all primes $\fp$ of degree $3$ and all admissible $\eta, \alpha, \beta$ gives the same values of $m$ as in Theorem \ref{thmN2}(4).
\end{rem}

\subsection{The case $n=4$, $d=2$}\label{ssN4}

\begin{thm}\label{thmN4}
Let $n=4$, let $\fp=T^2+\fp_1T+\fp_0$ be a prime of degree $2$, let $e\in \F_q^\times$ and $\kappa\colonequals \fp_0e^3$. Assume that
$\fp_0^3e^8\neq 1$, and let
$$
\cM\colonequals k(1+e\tau^3)\oplus k(\tau+\kappa\tau^2)=\{u\in R\mid \deg_\tau(u)\leq 3,\ u_3=eu_0,\ u_2=\kappa u_1\}.
$$
Then every nonzero element of $\cM$ acts invertibly on $\phi[\fp]$, and the image of $\cM$ in $\End_{\F_\fp}(\phi[\fp])\cong\Mat_4(\F_\fp)$
is a semifield code with nuclear parameters $(8;4,1,2;1)$.
\end{thm}

An element $e\in \F_q^\times$ with $\fp_0^3e^8\neq 1$ exists if and only if $q\notin\{2,3,5,9\}$ or $\fp_0\neq 1$. Indeed, if $q-1$ does not divide $8$, then
$e^8$ takes at least two values, and if $q-1$ divides $8$, then $e^8=1$ for all $e$, and $\fp_0^3=1$ only for $\fp_0=1$.
For every $q\geq 3$ and every $c\in \F_q^\times$ there is a prime of degree $2$ with $\fp_0=c$: the norm map $\F_{q^2}^\times\to \F_q^\times$ is surjective
with fibers of $q+1$ elements, and at most two elements of a fiber lie in $\F_q$. Hence Theorem \ref{thmN4} applies to some prime of degree $2$ for every $q\geq 3$.

\begin{proof}
Let $0\neq u=a(1+e\tau^3)+b(\tau+\kappa\tau^2)$ with $a,b\in k$. If $a=0$, then $u=b(1+\kappa\tau)\tau$ acts invertibly on $\phi[\fp]$ by Lemma \ref{lemSmall}.
Let $a\neq 0$. Since $u_3=eu_0$, Proposition \ref{propR1} applies with $\eta=e$ and
$$
\mu=\frac{1}{e^4\fp_0}.
$$
Suppose that $u$ does not act invertibly on $\phi[\fp]$. Then $W\colonequals \ker(u)\cap \phi[T-\mu]$ has exactly $q$ elements. Since
$\kappa e\mu=1$, we have in $R$
$$
(a+\kappa b\tau^2)(1+e\tau^3)=a+\kappa b\tau^2+ea\tau^3+\kappa e\,b\tau^5=u+\kappa e\,b\tau(\pi-\mu).
$$
Hence $u$ acts on $\phi[T-\mu]$ as the composition of $1+e\tau^3$ followed by $a+\kappa b\tau^2$. The map $1+e\tau^3$ is injective on
$\phi[T-\mu]$: if $w+ew^{q^3}=0$, then $w^{q^{12}}=e^{-4}w$, while $w^{q^{12}}=\mu^3w$, so $w\neq 0$ would give $e^4\mu^3=1$, i.e.,
$\fp_0^3e^8=1$. The map $a+\kappa b\tau^2$ is linear over $\F_{q^2}\subset k$, so its kernel on the $k$-vector space $\phi[T-\mu]$ is a
vector space over $\F_{q^2}$. Therefore $\#W$ is a power of $q^2$, a contradiction. Since $\dim_{\F_q}\cM=8=nd$, the image of $\cM$ is a semifield code.

It remains to compute the nuclear parameters. Put $X=1+e\tau^3$ and $Y=\tau+\kappa\tau^2$. These are elements of $\F_q\{\tau\}$, so they commute, and $X$ is a unit of $R_\fp$. The
nuclear parameters of $\cM$ are those of $\cM X^{-1}=k\oplus kv$, where $v=YX^{-1}$. We have $I_l(\cM X^{-1})=k$ by
Lemma \ref{lemNucHigher}(2).

\emph{Centralizer.} In $R_\fp$ we have $\tau^4=\theta$, so
$$
X(1-e\tau^3+e^2\theta\tau^2-e^3\theta^2\tau)=D, \qquad \text{where } D\colonequals 1-e^4\theta^3\in \F_\fp,
$$
and $D\neq 0$ because $X$ is a unit. Hence $v=\sum_{i=0}^3y_i\tau^i$ with $y_i\in \F_\fp$, and
$$
Dv=(\tau+\kappa\tau^2)(1-e^3\theta^2\tau+e^2\theta\tau^2-e\tau^3)\quad\text{gives}\quad Dy_1=1-\kappa e\theta\neq 0,
$$
because $\theta\notin \F_q$. By Lemma \ref{lemNucHigher}(1), $C(\cM X^{-1})\subseteq k_\fp$. An element $x\in k_\fp$ commutes with $v$ if and only if
$y_i(x-\sigma^i(x))=0$ for all $i$. Since $y_1$ is a unit, $\sigma(x)=x$, i.e., $x\in \F_\fp$. Thus $C(\cM X^{-1})=\F_\fp$, and $Z(\cM X^{-1})=\F_q$
by Lemma \ref{lemNucHigher}(3).

\emph{Right idealizer.} We have $I_r(\cM X^{-1})=X\cdot\{b\in R_\fp\mid \cM b\subseteq \cM\}\cdot X^{-1}$, so it is enough to
show that every $b\in R_\fp$ with $\cM b\subseteq \cM$ lies in $\F_q$. Every element of $R_\fp$ is uniquely $\sum_{j=0}^7x_j\tau^j$ with $x_j\in k$, and it lies in $\cM$ if and
only if $x_4=x_5=x_6=x_7=0$, $x_3=ex_0$ and $x_2=\kappa x_1$. Let $b=\sum_{j=0}^7b_j\tau^j$ with $\cM b\subseteq \cM$, and write $\sigma$ for the
$q$-Frobenius of $k$. Using $\tau^8=-\fp_1\tau^4-\fp_0$, the vanishing of the coefficients of $\tau^7,\tau^6,\tau^5$ in $Yb$ gives
$$
\sigma(b_6)+\kappa\sigma^2(b_5)=0,\qquad \sigma(b_5)+\kappa\sigma^2(b_4)=0,\qquad
\sigma(b_4)+\kappa\sigma^2(b_3)-\fp_1\kappa\sigma^2(b_7)=0,
$$
and the vanishing of the coefficients of $\tau^7,\tau^6,\tau^5,\tau^4$ in $Xb$ gives
\begin{align*}
b_7+e\sigma^3(b_4)&=0, & b_6+e\sigma^3(b_3)-\fp_1e\sigma^3(b_7)&=0,\\
b_5+e\sigma^3(b_2)-\fp_1e\sigma^3(b_6)&=0, & b_4+e\sigma^3(b_1)-\fp_1e\sigma^3(b_5)&=0.
\end{align*}
From the first four of these seven equations,
$$
b_5=-\kappa\sigma(b_4),\qquad b_6=\kappa^2\sigma^2(b_4),\qquad b_7=-e\sigma^3(b_4),\qquad
b_3=-\kappa^{-1}(1+\fp_1\kappa e)\sigma^3(b_4).
$$
Substituting into the fifth equation, the terms with $\fp_1$ cancel and we get
$$
\kappa^{-1}(\kappa^3-e)\,\sigma^2(b_4)=0.
$$
Now $\kappa^3-e=e(\fp_0^3e^8-1)\neq 0$, so $b_4=0$ and then $b_3=b_5=b_6=b_7=0$. The last two equations give $b_2=b_1=0$. So
$b=b_0\in k$, and the condition $x_3=ex_0$ for $Xb=b_0+e\sigma^3(b_0)\tau^3$ gives $\sigma^3(b_0)=b_0$, i.e., $b_0\in \F_q$.
\end{proof}

\subsection{The case $n=d=3$}\label{ssN3}
Let $n=d=3$, so that $k=\F_{q^3}$, $\pi=\tau^3$ and $\fp=T^3+\fp_2T^2+\fp_1T+\fp_0$. The semifield codes with nuclear parameters $(9; 3, 1, 3; 1)$
constructed in \cite[\S 5]{MP} have residual kernels of dimension one and two, as we explain in the next theorem; for $n=d$ the analogue of
Lemma \ref{lemNucHigher} is \cite[Lemma 5.2]{MP}.

\begin{thm}\label{thmN3}
Let $n=d=3$.
\begin{enumerate}
\item Assume $\fp_2\neq 0$, and let $c\in k$ with $N(c)=-\fp_2$. Then
$$
\cM'_c\colonequals k\oplus k(\tau-c^{-q}\tau^2)\oplus k(\tau^3-c^{-1}\tau^4)
$$
satisfies \eqref{eqSFdim}, and its nuclear parameters are $(9; 3, 1, 3; 1)$. For $\fp_2=-1$ and $c=1$ this is \cite[Prop. 5.7]{MP}.
\item \cite[Thm. 5.5 and Prop. 5.6]{MP} Let $\beta,\kappa\in \F_q^\times$ with $\beta\kappa^2=-\fp_0$. Then
\begin{align*}
\cM_{\beta,\kappa}&\colonequals k\,(\tau+\beta)(\tau^4+\kappa)\oplus k\tau^2\oplus k\tau^3\\
&=\{u\in R\mid \deg_\tau(u)\leq 5,\ u_0=\beta\kappa u_5,\ u_1=\kappa u_5,\ u_4=\beta u_5\}
\end{align*}
satisfies \eqref{eqSFdim}, and its nuclear parameters are $(9; 3, 1, 3; 1)$.
\end{enumerate}
\end{thm}
\begin{proof}
(1) First let $\fp_2=-1$ and $c=1$, and let $0\neq u=a_0+a_1(\tau-\tau^2)+a_2(\tau^3-\tau^4)$ with $a_0, a_1, a_2\in k$. If $a_2=0$, then
$\deg_\tau(u)\leq 2$, and $u$ acts invertibly on $\phi[\fp]$ by Lemma \ref{lemSmall}. Let $a_2\neq 0$. Replacing $u$ by $a_2^{-1}u$, we may
assume $a_2=1$. If $a_0=0$, then $u=(a_1+\tau^2)\,\tau\,(1-\tau)$, and each of the three factors acts invertibly on $\phi[\fp]$ by Lemma \ref{lemSmall}.
Let $a_0\neq 0$. In \eqref{s4eqU} we have $f_0=a_0+T$, $f_1=a_1-T$, $f_2=-a_1$, and a direct computation gives
$$
\det(U)=-T^4+T^3+(\text{terms of degree}\leq 2);
$$
here the two terms $\pm\Tr(a_1)T^3$, coming from $T\cdot N(f_1)$ and from the trace term, cancel. By \eqref{s4eqDet} with $s=4$, we have
$\chi_u=-\det(U)$, so $\Tr(\pi\mid \ker u)=1$. If $u$ does not act invertibly on $\phi[\fp]$, then by Proposition \ref{propRes}(a) and (c) the
residual kernel $V_u'$ is a line over $\F_q$, on which $\pi$ acts as multiplication by $1+\fp_2=0$. This is impossible, because $\pi$ is injective.
Hence $\cM'_1$ satisfies \eqref{eqSFdim}. Its nuclear parameters are computed in \cite[Prop. 5.7]{MP}.

In general, put $\nu=N(c)=-\fp_2$ and $\fp'(T)=\nu^{-3}\fp(\nu T)$. Then $\fp'$ is a prime of degree $3$ with $\fp'_2=-1$, so the space
$\cM'_1$ is a semifield code in $R_{\fp'}$ with nuclear parameters $(9; 3, 1, 3; 1)$. Let $\alpha$ be the ring automorphism of $R$
which is the identity on $k$ and has $\alpha(\tau)=c^{-1}\tau$. Then $\alpha(\tau^2)=c^{-1-q}\tau^2$, $\alpha(\pi)=\nu^{-1}\pi$ and $\alpha(\tau^4)=\nu^{-1}c^{-1}\tau^4$, so
$\alpha(\cM'_1)=\cM'_c$, and $\alpha(\fp'(\pi))=\fp'(\nu^{-1}\pi)=\nu^{-3}\fp(\pi)$. Let $\gamma\in \overline{k}$ with $\gamma^{q-1}=c$, and let
$g\colon \overline{k}\to \overline{k}$ be the $\F_q$-linear bijection $x\mapsto \gamma x$. Then $g\circ w=\alpha(w)\circ g$ for $w\in k$ and for
$w=\tau$, hence for all $w\in R$. In particular, $g$ maps $\phi[\fp']=\ker \fp'(\pi)$ onto $\ker \fp(\pi)=\phi[\fp]$, and $\alpha(w)$ acts on
$\phi[\fp]$ as $g\circ w\circ g^{-1}$. Thus $g$ identifies the semifield code $\cM'_1$ acting on $\phi[\fp']$ with the space $\cM'_c$ acting
on $\phi[\fp]$, which proves (1).

(2) We explain the argument of \cite[Thm. 5.5]{MP} in terms of the residual kernel, and we refer to \cite{MP} for the computations and
for the nuclear parameters. The two descriptions of $\cM_{\beta,\kappa}$ agree, because $(\tau+\beta)(\tau^4+\kappa)=\beta\kappa+\kappa\tau+\beta\tau^4+\tau^5$.
If $0\neq u\in \cM_{\beta,\kappa}$ and $u_5=0$, then $u\in k\tau^2\oplus k\tau^3$ acts invertibly on $\phi[\fp]$ by Lemma \ref{lemSmall}. Otherwise we may
assume $u_5=1$, so that $u_0=\beta\kappa\neq 0$ and $\deg_\tau(u)=d+2$. Suppose that $u$ does not act invertibly on $\phi[\fp]$.
\begin{enumerate}
\item[(i)] By Proposition \ref{propRes}(a), the residual kernel $V_u'$ is a plane over $\F_q$. Let $P$ be the matrix of $\pi$ acting on $V_u'$.
\item[(ii)] By Proposition \ref{propRes}(b), the condition $u_0=\beta\kappa u_5$ fixes $\det(P)=\beta^3\kappa^3/\fp_0$.
\item[(iii)] By Proposition \ref{propRes}(c), $\Tr(P)$ and $\Tr(P^{-1})$ are determined by the traces of $\pi$ and of $\pi^{-1}$ on $\ker(u)$, which by
\eqref{s4eqDet} are read off from the coefficients of $T^4$ and of $T$ in $\det(U)$ \cite[Lemma 5.4]{MP}. By \eqref{s4eqU} and the conditions
$u_1=\kappa u_5$ and $u_4=\beta u_5$, the free coefficients $u_2, u_3$ enter these traces only through $L=\Tr(u_2)-\beta\Tr(u_3)$.
\item[(iv)] Every invertible $2\times 2$ matrix $P$ satisfies $\Tr(P)=\det(P)\cdot \Tr(P^{-1})$. Substituting (ii) and (iii) into this identity,
the terms with $L$ cancel because $\beta\kappa^2=-\fp_0$, and the resulting equation says that $\fp(-\kappa/\beta)=0$. This is impossible,
because $\fp$ is irreducible of degree $3$ and $-\kappa/\beta\in \F_q$. \qedhere
\end{enumerate}
\end{proof}

%======================================================================
\section{Computations}\label{secComp}

In this section we report on some computer calculations.

Besides $k$, the ring $R$ contains the commutative subring $\F_q\{\tau\}$ of twisted polynomials with coefficients in $\F_q$.
For an $\F_q$-subspace $V\subset \F_q\{\tau\}$ of dimension $d$ whose elements have degree less than $nd$, let
\begin{equation}\label{eqcMU}
\cM_V\colonequals k\cdot V=\left\{\sum_{v\in V} a_v v\mid a_v\in k\right\}\subset R.
\end{equation}
This is a left $k$-subspace of $R$ with $\dim_{\F_q}\cM_V=nd$, because a basis of $V$ over $\F_q$ is linearly independent over $k$.
For example, $V=\F_q\oplus \F_q\tau\oplus\cdots\oplus \F_q\tau^{d-1}$ gives the code of Example \ref{exPetit}. The space $\cM$ of
Theorem \ref{thmN4} is of the form \eqref{eqcMU}, and so are the spaces of Theorem \ref{thmN2} for $\eta, \alpha, \beta\in \F_q$ and the spaces of
Theorem \ref{thmN3} (in (1) for $c\in \F_q$). For small $q$, $n$ and $d$ one can search for semifield codes among the spaces $\cM_V$. For $n=d=3$ and
$q\in \{2, 3\}$ the results of an exhaustive search are reported in \cite[Example 5.9]{MP}.

To decide whether $\cM_V$ is a semifield code, and to compute its nuclei, we use matrices. Let $E$ be a finite field containing $k$ and $\F_\fp$.
The $E$-algebra $R_\fp\otimes_{\F_\fp}E\cong \Mat_n(E)$ has, up to isomorphism, a unique module of dimension $n$ over $E$. It is given by
$$
\tau\longmapsto \begin{pmatrix} 0 & & & \theta\\ 1 & 0 & & \\ & \ddots & \ddots & \\ & & 1 & 0\end{pmatrix},\qquad
\lambda\longmapsto \diag\left(\lambda, \lambda^{q^{n-1}}, \dots, \lambda^{q}\right)\quad (\lambda\in k),
$$
i.e., $\tau e_i=e_{i+1}$ for $0\leq i\leq n-2$, $\tau e_{n-1}=\theta e_0$ and $\lambda e_i=\lambda^{q^{n-i}}e_i$ on the standard basis
$e_0,\dots,e_{n-1}$ of $E^n$. Indeed, these matrices satisfy $\tau^n=\theta$ and $\tau\lambda=\lambda^q\tau$. An element of $R_\fp$ is a unit
if and only if its matrix is invertible. Since the determinant of the matrix of $\lambda$ is $N(\lambda)$, the semifield condition for $\cM_V$ can be
checked on representatives of $(k^d\setminus 0)/k^\times$. The nuclei are computed as the idealizers and the centralizer of the code by linear algebra over $\F_q$.

To distinguish semifield codes with the same nuclear parameters we use the following invariant.
For a semifield code $\cM$, a polynomial $f$ with coefficients in the prime field of $\F_q$, and a nonzero $X\in \cM$,
consider the multiset $\Omega_f(X)\colonequals\{\rank f(X^{-1}Y)\mid Y\in \cM\setminus\{0\}\}$, where the rank is over $\F_q$. If $\cM'=A\cM^\rho B$ as in $\S$\ref{ssNP}, then
$X'^{-1}Y'=B^{-1}(X^{-1}Y)^\rho B$ for $X'=AX^\rho B$, $Y'=AY^\rho B$, so $\Omega_f(X')=\Omega_f(X)$.
Hence the multiset $\{\Omega_f(X)\mid X\in \cM\setminus\{0\}\}$ is an invariant of equivalence.
If $\cM$ is a left $k$-subspace of $R_\fp$, then $\Omega_f(aX)=\Omega_f(X)$ for $a\in k^\times$, because $(aX)^{-1}Y=X^{-1}(a^{-1}Y)$,
so it is enough to compute $\Omega_f(X)$ for one $X$ on each left $k$-line of $\cM$.

\begin{example}\label{exFurther}
The following results were obtained by computer.
\begin{enumerate}
\item Let $q=2$, $n=4$ and $d=3$. For both primes $\fp=T^3+T^2+1$ and $\fp=T^3+T+1$, the code
$$
\cM_V=k\oplus k\tau^8\oplus k(\tau^3+\tau^5)
$$
is a semifield code in $\End_{\F_\fp}(\phi[\fp])\cong \Mat_4(\F_8)$ with nuclear parameters $(12; 4, 2, 3; 1)$. We do not know a family
of semifield codes with these nuclear parameters defined for every $q$.
\item Let $n=4$ and $d=2$. For $q\in\{3, 5, 7, 11, 13\}$ the condition $\fp_0^3e^8\neq 1$ of Theorem \ref{thmN4} is also necessary for the space
$\cM$ of that theorem to give a semifield code. For $q=2$, where Theorem \ref{thmN4} does not apply, and $\fp=T^2+T+1$, the space
$k(1+\tau^4)\oplus k(\tau+\tau^3+\tau^4)$ gives a semifield code with nuclear parameters $(8; 4, 1, 2; 1)$.
\item Let $q=3$. The semifield codes of Theorem \ref{thmN2} with $d=4$ and those of Theorem \ref{thmN4} have nuclear parameters
$(8; 2, 1, 4; 1)$ and $(8; 4, 1, 2; 1)$, respectively. Hence these codes are not equivalent, but the corresponding semifields could
belong to the same Knuth orbits. This is not the case. If a semifield in the Knuth orbit of a semifield $\cS$ of
Theorem \ref{thmN4} is isotopic to a semifield of Theorem \ref{thmN2}, then, comparing the nuclei, it is isotopic to the opposite semifield of $\cS$,
i.e., the semifield with the multiplication $x\circ' y=y\circ x$. The above invariant with $f=x^2+1$ takes the same value on the semifield codes of
the opposite semifields of all the semifields of Theorem \ref{thmN4}, and this value is different from its values on the codes of
Theorem \ref{thmN2} with $d=4$, for all primes $\fp$ of degree $4$ and all admissible $\eta, \alpha, \beta$. On the latter codes the invariant takes $41$ different values,
so for $q=3$ and $d=4$ Theorem \ref{thmN2} gives at least $41$ pairwise non-isotopic semifields.
\end{enumerate}
\end{example}

%======================================================================
\section{Comparison with known semifields}\label{secNovelty}

Recall from $\S$\ref{ssIntroSF} and $\S$\ref{ssNP} that the nuclear parameters $(N; a, b, c; z)$ of a semifield code are the $\F_q$-dimensions 
of the corresponding semifield, of its left, middle and right nuclei, and of its center, that they are invariant under isotopy, and that 
the nuclear parameters of the semifields in the Knuth orbit of a semifield are obtained by permuting $(a, b, c)$ \cite{Knuth}. 
Thus, a semifield is not isotopic to any semifield in the Knuth orbit of another semifield as soon as the multisets $\{a, b, c\}$
of the two semifields are different. The semifield codes of Theorem \ref{thmN2} for even $d\geq 4$, of Theorem \ref{thmN4}, and of Example \ref{exFurther}(1) give the following multisets, always with center $\F_q$:
\begin{center}
\begin{tabular}{|l|l|l|l|}
\hline
$N$ & $\{a,b,c\}$ & $q$ & source \\
\hline
$2d$, $d\geq 4$ even & $\{1,2,d\}$ & all & Theorem \ref{thmN2}; for $d=4$ and $q\geq 3$ also Theorem \ref{thmN4} \\
\hline
$12$ & $\{2,3,4\}$ & $2$ & Example \ref{exFurther}(1) \\
\hline
\end{tabular}
\end{center}
To the best of our knowledge, neither of these multisets is realized by the known families of semifields with center $\F_q$
(see the surveys \cite{LP}, \cite{SheekeySurvey}, \cite{MarPol}). More precisely, we compared them with the following families.
Note that if a semifield of dimension $N$ over its center $\F_q$ is two-dimensional over one of its nuclei, then $N/2\in\{a,b,c\}$. Hence the multiset
$\{2,3,4\}$ for $N=12$ is not realized by such semifields, and in items (2) and (4) below this applies to the families of \cite{JMPT}, \cite{EMPT}, \cite{HMO}, \cite{KSZ}
and to Knuth's semifields of types II, III and IV.

\begin{enumerate}
\item For Albert's generalized twisted fields \cite{Albert}, for Sheekey's semifields $S_{n,s,1}(\eta,\rho)$
\cite[\S 4.2]{Sheekey}, and for the first family of \cite{LSS}, the greatest common divisor of any two of $a,b,c$ divides the third. Both multisets violate
this: $\gcd(2,d)\nmid 1$ for even $d$, and $\gcd(2,4)\nmid 3$. The same holds for the generalization of Sheekey's semifields in \cite[Cor.~6.6]{Pumplun26}, for $s>2$, in
which $\rho$ is replaced by an arbitrary $\F_q$-linear bijection $\sum_{i\in I}y_i\sigma^i$ of $\F_{q^n}$, with $y_i\neq 0$ for $i\in I$ and $\sigma$ a generator of
$\Gal(\F_{q^n}/\F_q)$: then $a$ is the greatest common divisor of $n$ and the elements of $I$, $b$ is the greatest common divisor of $n$ and the integers $s-i$, $i\in I$,
and $c=s$. For the other algebras of \cite{Pumplun26} the nuclei are not determined there.
\item Several families have two isomorphic nuclei, whereas the entries of both multisets are distinct. This applies to the following families.
\begin{itemize}
\item The cyclic semifields of Petit \cite{Petit} and Sandler \cite{Sandler}, with nuclear parameters $(nd;n,n,d;1)$ \cite[\S 3.1]{Sheekey}, and the generalized
cyclic semifields of \cite{JMPT}, with nuclear parameters $(2n;n,2,2;1)$.
\item The six families of \cite{EMPT}. These semifields have order $q^{2n}$, center $\F_q$ and left nucleus of order $q^n$, and their middle and right nuclei
both have order $q$, or, in the one family with $n$ even, both have order $q^2$ \cite[Thm. 1.1]{EMPT}.
\item Knuth's semifields of types II, III and IV, in which a subfield over which the semifield has dimension two is equal to two of the nuclei
\cite[Thm. 7.4.1]{Knuth}; those of type II are the semifields of Hughes and Kleinfeld.
\item The semifields of \cite{HMO}. Their semifield codes are the sets of matrices
$\left(\begin{smallmatrix} x & y\\ f(y) & x^r\end{smallmatrix}\right)$, $x, y\in \F_{r^2}$, where $r$ is a prime power and $f$ is a suitable additive map of $\F_{r^2}$.
The map which sends a matrix to its adjugate is an anti-automorphism of the ring $\Mat_2(\F_{r^2})$, and it maps the above matrix to the matrix of the same form with $(x^r, -y)$ in
place of $(x, y)$. Hence it preserves the code and interchanges its left and right idealizers, so the left and middle nuclei are isomorphic.
\item The new family of semifields of \cite[\S 6]{Kolsch}, whose left and right nuclei are isomorphic \cite[Thm.~6.14]{Kolsch}, and the family $\mathcal{D}_{n,s}$ of \cite{LSS}, with nuclear
parameters $(2ts;t,t,s;1)$.
\item The semifields in the Knuth orbit of a semifield isotopic to a commutative one, because in a commutative semifield
the left and right nuclei coincide (see, e.g., \cite{LP}).
\end{itemize}
\item The algebras of \cite{Thompson} contain Knuth's generalized Dickson semifields. Such an algebra of order $q^{2d}$ is $K\oplus K$, where $K=\F_{q^d}$ and $q$ is odd, with the multiplication
$$
(u,v)(x,y)=\left(ux+c\,\sigma_1(v)\sigma_2(y),\ \sigma_3(u)y+v\sigma_4(x)\right),
$$
where $c$ is a nonsquare in $K$ and $\sigma_1, \dots, \sigma_4\in \Aut(K)$. Put $\alpha=\sigma_1\sigma_3$, $\beta=\sigma_2\sigma_4$,
$\gamma=\sigma_3^{-1}\sigma_2^{-1}\sigma_1\sigma_4$ and $\delta=\sigma_3^{-1}\sigma_4$. A direct computation of the associators of the elements $(\lambda, 0)$, $\lambda\in K$, shows that the intersections of the left, middle and right nuclei
with $K=K\oplus 0$ are the fixed fields in $K$ of $\alpha$, $\gamma$ and $\beta$, respectively. By \cite[Prop.~2.4]{Thompson}, if the left nucleus is not contained in $K$, then $\beta=\gamma=1$;
if the middle nucleus is not contained in $K$, then $\alpha=\beta=1$; and if the right nucleus is not contained in $K$, then $\alpha=\gamma=1$. In each of these cases
two of the nuclei contain $K$, so two of $a,b,c$ are at least $d$, which is not the case for $\{1,2,d\}$ with $d\geq 4$, and for $\{2,3,4\}$ with $d=6$.
In the remaining case the three nuclei are the fixed fields in $K$ of $\alpha$, $\gamma$ and $\beta$. Then $a,b,c$ divide $d$, which excludes $\{2,3,4\}$ for $d=6$. Moreover,
an element $(\lambda, 0)$ of the three nuclei commutes with all elements if and only if $\sigma_3(\lambda)=\sigma_4(\lambda)$, so the center is the fixed field of the group generated by
$\alpha$, $\beta$ and $\delta$. If the center is $\F_q$, then $\alpha=\Frob_q^x$, $\beta=\Frob_q^y$ and $\delta=\Frob_q^w$ for some integers $x, y, w$, and
$\gamma=\alpha\beta^{-1}\delta^2=\Frob_q^z$ with $z=x-y+2w\equiv x+y\Mod{2}$. For even $d$, the multiset $\{1,2,d\}$ requires $x,y,z$ to be, in some order,
zero, even and odd modulo $d$, which contradicts this congruence.
\item The semifields of \cite{KSZ} have order $q_0^{2ts}$ for a prime power $q_0$ and integers $t\geq 1$, $s\geq 2$. Their right nucleus has order $q_0^{ts}$
\cite[Thm.~3.7]{KSZ}, and their left and middle nuclei are isomorphic to subfields $N_l$ and $N_m$ of $\F_{q_0^{2t}}$ which are defined by two conditions
differing only by an application of $\varsigma^s$, where $\varsigma(x)=x^{q_0^t}$ \cite[Thm.~3.6]{KSZ}. Hence $N_l=N_m$ if $s$ is even, and
$N_l\cap \F_{q_0^t}=N_m\cap \F_{q_0^t}$ if $s$ is odd. Suppose that such a semifield has center $\F_q$, right nucleus of order $q^d$ with $d$ even, and left and middle
nuclei of orders $q$ and $q^2$, in some order. Then $s$ is odd. Since $\F_{q^2}$ is a subfield of $\F_{q_0^{2t}}$, we have $q_0^t=q^j$ for an integer $j$, and
$q^{js}=q_0^{ts}=q^d$ shows that $j$ is even. Hence $\F_{q^2}\subseteq \F_{q_0^t}$, so the nucleus of order $q^2$ is contained in both $N_l$ and $N_m$, a contradiction.
\item For the semifields of \cite{Kantor} we have $a=b=c=1$, and for Knuth's semifields of type I the three nuclei are equal to the center \cite[\S 6]{EMPT}.
\end{enumerate}

Classifications of semifields by computer are available only for small orders. Among the semifields of this paper, only those of order $2^8$ fall in such a range 
(Theorem \ref{thmN2} for $q=2$ and $d=4$, and Example \ref{exFurther}(2)): they are two-dimensional over a nucleus of order $2^4$,
so each of them lies in the Knuth orbit of one of the $757$ semifields classified in \cite{GLPS}.

%======================================================================
\section*{Declaration of generative AI and AI-assisted technologies in the manuscript preparation process}

During the preparation of this work, the authors used Claude (Anthropic) and ChatGPT (OpenAI) to assist with the literature search, computational experiments, and verification of examples, including the computations reported in Section \ref{secComp}. These tools also provided assistance in exploring constructions, developing proofs, and refining the exposition. The authors have reviewed and verified the results and take full responsibility for the content and correctness of the paper.

\bibliographystyle{amsalpha}
\bibliography{bibliography}

\end{document}

%% file: settings.tex
\usepackage[all]{xypic}
\usepackage{tikz}
\usepackage{ragged2e}
\usetikzlibrary{arrows} 
\usetikzlibrary{decorations.markings}
\usepackage{graphicx}
\usepackage{bm}
\usepackage{float}
\usepackage{epsf}
\usepackage{verbatim} 
\usepackage{amsmath}
\usepackage{amsfonts}
\usepackage{amssymb}
\usepackage{mathrsfs}
\usepackage{amsthm}
\usepackage{newlfont}
\usepackage{enumitem}
\usepackage[new]{old-arrows}
\usepackage{booktabs}
\usepackage{enumitem}
\usepackage{makecell}
\usepackage[multiple]{footmisc}
\usepackage[answerdelayed,lastexercise]{exercise}
\usepackage[hidelinks]{hyperref}
\usepackage{mleftright}

\usepackage{fnpct}
\usepackage{colonequals} % From Poonen's "writing"
\usepackage{stmaryrd}

\usepackage{apptools}
\usepackage{chngcntr}
\usepackage[margin=1in]{geometry}

\newtheorem{thm}{Theorem}[section]
\newtheorem{prop}[thm]{Proposition}
\newtheorem{lem}[thm]{Lemma}
\newtheorem{cor}[thm]{Corollary}

\theoremstyle{definition}
\newtheorem{defn}[thm]{Definition}

\newtheorem{example}[thm]{Example}

\theoremstyle{remark}
\newtheorem{rem}[thm]{Remark}

\numberwithin{equation}{section}
\numberwithin{thm}{section}

\makeatletter 
\newcommand\mynobreakpar{\vspace{0.02in}\par\nobreak\@afterheading}  
\makeatother

\makeatletter
\@addtoreset{footnote}{section}
\makeatother

\usepackage{xcolor}
\hypersetup{
	colorlinks,
	linkcolor={red!50!black},
	citecolor={blue!50!black},
	urlcolor={blue!80!black}
}

\AtBeginDocument{%
	\def\MR#1{}
}

%% file: mymacros.tex
\DeclareMathOperator{\Hom}{Hom}
\DeclareMathOperator{\End}{End}
\DeclareMathOperator{\Aut}{Aut}
\DeclareMathOperator{\rank}{rank}

\DeclareMathOperator{\Frob}{Frob}

\DeclareMathOperator{\Mat}{Mat}

\DeclareMathOperator{\Gal}{Gal}

\DeclareMathOperator{\Tr}{Tr}

\DeclareMathOperator{\diag}{diag}
 
\DeclareMathOperator{\Nr}{Nr}

\DeclareMathOperator{\lcm}{lcm}

\newcommand{\id}{\mathrm{id}}

\newcommand{\fp}{\mathfrak{p}}
\newcommand{\fq}{\mathfrak{q}}

\newcommand{\cC}{\mathcal{C}}

\newcommand{\cM}{\mathcal{M}}

\newcommand{\cS}{\mathcal{S}}

\newcommand{\F}{\mathbb{F}}

\newcommand{\To}{\longrightarrow}

\newcommand{\twist}[1]{#1\!\left\{\tau\right\}}

\newcommand{\Mod}[1]{\ (\mathrm{mod}\ #1)}